\documentclass[11pt]{amsart}

\usepackage[margin=1.15in]{geometry}
\usepackage{amsmath,amssymb,amsthm,mathtools}
\usepackage{enumitem}
\usepackage{booktabs}
\usepackage{tikz}
\usetikzlibrary{arrows.meta}
\usepackage[hidelinks]{hyperref}

\newtheorem{theorem}{Theorem}[section]
\newtheorem{proposition}[theorem]{Proposition}
\newtheorem{lemma}[theorem]{Lemma}
\newtheorem{corollary}[theorem]{Corollary}
\theoremstyle{definition}
\newtheorem{definition}[theorem]{Definition}
\newtheorem{example}[theorem]{Example}
\theoremstyle{remark}
\newtheorem{remark}[theorem]{Remark}

\newcommand{\dC}{\overrightarrow{C}}
\newcommand{\C}{\mathbb{C}}
\newcommand{\R}{\mathbb{R}}
\newcommand{\Z}{\mathbb{Z}}
\newcommand{\cA}{\mathcal{A}}
\newcommand{\Spec}{\operatorname{Spec}}
\newcommand{\Arg}{\operatorname{Arg}}
\newcommand{\diag}{\operatorname{diag}}
\newcommand{\Phibar}{\overline{\Phi}}

\begin{document}

\title[Complex adjacency eigenvectors as drawings of digraphs]{When do complex adjacency eigenvectors draw a digraph?\\ Level maps, twists and degeneracy}

\author{Versha Verma}
\address{Department of Mathematics, School of Engineering and Applied Sciences, Bennett University, Greater Noida, Uttar Pradesh 201310, India}
\email{versha9798@gmail.com}

\author{Gopinath Sahoo}\thanks{Corresponding author (email: \texttt{sahoo.gopi@gmail.com}).}
\address{Department of Mathematics, School of Engineering and Applied Sciences, Bennett University, Greater Noida, Uttar Pradesh 201310, India}
\email{sahoo.gopi@gmail.com}

\subjclass[2020]{05C50, 05C20, 05C22, 05C62, 15A18}
\keywords{Complex adjacency matrix, Hermitian adjacency matrix, digraph, spectral graph drawing, magnetic Laplacian, gain graph, cospectral digraphs}

\begin{abstract}
Sahoo [Linear Multilinear Algebra 69 (2021) 193--207] defined the complex adjacency matrix $\cA(D)$ of an oriented graph $D$: an arc $(u,v)$ puts $1+i$ in position $(u,v)$ and $1-i$ in position $(v,u)$. He also remarked that an eigenvector of $\cA(D)$, plotted in the complex plane, gives a picture of a directed cycle. This paper asks how far such pictures can be trusted. Since $\cA(D)/\sqrt2$ is the adjacency matrix of a gain graph with gains in the eighth roots of unity, one gets $\lambda_1(\cA(D))\le\sqrt2\,\rho(G)$ for the underlying graph $G$, with equality exactly when $D$ has a homomorphism $\ell$ to the directed $8$-cycle. In that case the top eigenvector is a \emph{level map}: vertex $v$ appears at angle $-\pi\ell(v)/4$ and at distance from the origin equal to its entry in the Perron vector of $G$. Such a drawing merges vertices with equal level and equal Perron entry, cannot distinguish levels that agree modulo $8$, and holds no information beyond $\ell$ and the Perron vector. For cycle digraphs the whole spectrum is governed by one number, the twist $\Phi=(f-b)\pi/4$. From it we recover Sahoo's results on cycle digraphs and obtain a complete description of cospectral and counter-spectral pairs and of eigenvalue multiplicities. In the directed $n$-cycle, the eigenvector that draws the regular $n$-gon lies about $n/4$ eigenvalues below the top and belongs to a two-dimensional eigenspace when $4\mid n$ and $n\neq 8$; the top eigenvector winds around the origin roughly $n/8$ times. In any eigenspace of dimension two or more, two prescribed vertices can always be sent to the same point by a unit eigenvector. We then propose some remedies: replacing the phase $\pi/4$ by $2\pi/m$, alias-free level maps for graded digraphs, layered drawings obtained by unwrapping phases, and an arc-consistency score bounded below by $\lambda_1(\cA(D))/(\sqrt2\,\rho(G))$. Finally, we prove that level maps are stable under arc reversals. If the arcs of a matching $F$ in a balanced digraph are reversed, the Perron mass of the vertices drawn at a wrong level is at most $27.4\sum_{(u,v)\in F}(p_u^2+p_v^2)/(\rho(G)-\lambda_2(G)-\sqrt2)^2$, so mistakes at peripheral vertices hardly affect the drawing. The proof rests on an exact ground-state identity for $\rho(G)-\lambda_1$. The same analysis, together with experiments, suggests choosing the smallest period $m$ that avoids aliasing.
\end{abstract}

\maketitle

\section{Introduction}

In spectral graph drawing one places the vertices of an undirected graph at the entries of a few eigenvectors of its adjacency or Laplacian matrix \cite{Hall,Koren03,Koren05}. The justification is variational. Extreme eigenvectors optimise Rayleigh quotients, and these quotients reward layouts in which adjacent vertices sit close together. None of this carries over directly to a digraph $D$. Its adjacency matrix is in general not symmetric, need not be diagonalisable, and has complex eigenvalues.

Hermitian matrices offer a way around this. Bapat, Kalita and Pati \cite{BKP} worked with complex weights of modulus one. Guo and Mohar \cite{GuoMohar}, and independently Liu and Li \cite{LiuLi}, introduced the Hermitian adjacency matrix with entries $\pm i$; Mohar \cite{Mohar} later proposed sixth roots of unity, and we use the notation $H_\theta$ for the corresponding one-parameter family, as in \cite{AALMX}. Magnetic Laplacians \cite{LiebLoss,Shubin} are close relatives. They have been used to visualise \cite{Fanuel} and cluster \cite{CLSZ,LaenenSun} directed networks, and as the basis of graph neural networks \cite{MagNet}.

Sahoo \cite{Sahoo} introduced the \emph{complex adjacency matrix} $\cA(D)$ of a digraph without opposite arcs. An arc $(u,v)$ contributes $1+i$ in position $(u,v)$ and $1-i$ in position $(v,u)$. Sahoo determined the spectra and eigenvectors of cycle digraphs and directed trees, and showed that the arguments of eigenvector entries record the orientations of edges. He further observed \cite[p.~199]{Sahoo} that for a directed cycle, if one plots an eigenvector whose entries are not all real and joins the points along the arcs, the result ``gives a structural visualization of the digraph''. We find this idea appealing. A Hermitian matrix has complex eigenvectors, so a single eigenvector already defines a planar drawing $v\mapsto x_v\in\C$, and the second coordinate is there only because $D$ is not symmetric.

The questions we address are the obvious ones. When is such a drawing faithful? Which eigenvector should be drawn? Is the drawing canonical? The answers turn out to be mixed.

\begin{enumerate}[label=(\arabic*),leftmargin=*]
\item \emph{Balanced digraphs.} We have $\lambda_1(\cA(D))\le\sqrt2\,\rho(G)$, and equality holds if and only if $D$ has a homomorphism $\ell$ to the directed $8$-cycle (Theorem~\ref{thm:bound}; this is the specialisation of a known fact about gain graphs). When it does, the top eigenvector is a level map (Theorem~\ref{thm:level}): $v$ sits at angle $-\pi\ell(v)/4$ and radius $p_v$, where $p$ is the Perron vector of the underlying graph. So the drawing identifies vertices with the same level modulo $8$ and the same centrality, and it contains nothing beyond $\ell$ and $p$ (Corollary~\ref{cor:levelmap}). Every eigenvector belonging to a simple eigenvalue lies on four lines through the origin.
\item \emph{Cycle digraphs.} The spectral theory of cycle digraphs with respect to $\cA$ is controlled by the twist $\Phi=(f-b)\pi/4$ (Theorem~\ref{thm:cycle}). This yields \cite[Theorems~3.1, 3.2, 3.7, 3.8 and Observation~3.5]{Sahoo}, shows that the largest eigenvalue determines the whole spectrum, and gives a complete classification of cospectral pairs, counter-spectral pairs and eigenvalue multiplicities (Corollaries~\ref{cor:lambda1}--\ref{cor:counter}, Proposition~\ref{prop:mult}, Table~\ref{tab:types}).
\item \emph{Directed cycles.} For $\dC_n$ the eigenvector that draws the regular $n$-gon lies roughly $n/4$ eigenvalues below the top, and it is degenerate when $4\mid n$, $n\neq8$. The top eigenvector winds about $n/8$ times around the origin (Proposition~\ref{prop:dcycle}).
\item \emph{Degeneracy.} If an eigenspace has dimension at least two, then for any two prescribed vertices some unit eigenvector in it places them at the same point (Proposition~\ref{prop:degenerate}). For cycle digraphs with $\Phi\equiv\pi$ this happens for every eigenvalue, the largest included.
\item \emph{Remedies.} If $\pi/4$ is replaced by $2\pi/m$, the top drawing becomes the image of a homomorphism to $\dC_m$ (Proposition~\ref{prop:tuned}), and for graded digraphs level aliasing disappears (Corollary~\ref{cor:alias}). Unwrapping phases produces layered drawings (Proposition~\ref{prop:unwrap}), and a simple arc-consistency score is bounded below by $\lambda_1(\cA(D))/(\sqrt2\,\rho(G))$ (Proposition~\ref{prop:kappa}).
\item \emph{Stability.} The deficit $\rho(G)-\lambda_1(H_\theta(D))$ is exactly a magnetic ground-state energy in the geometry of the Perron vector (Lemma~\ref{lem:groundstate}). Using this, we show that reversing a set $F$ of arcs in a balanced digraph lowers the top eigenvalue by at most $4\sin^2\theta\sum_{(u,v)\in F}p_up_v$, rotates the top eigenvector by an angle controlled by the Perron mass at the endpoints of $F$ and the spectral gap of $G$, and changes the drawn level only on a set of small Perron mass (Theorem~\ref{thm:stability}, Corollary~\ref{cor:stabA}). Experiments indicate that the smallest alias-free phase recovers levels best (Table~\ref{tab:phase}).
\end{enumerate}

We should be clear about what is new. Several ingredients belong to the standard theory of gain graphs \cite{Zaslavsky,Reff} and magnetic operators \cite{LiebLoss,Shubin}. Switching equivalence of balanced gain graphs to their underlying graphs (Lemma~\ref{lem:switch}) is classical. The inequality of Theorem~\ref{thm:bound} and its equality case are known for complex unit gain graphs \cite{MKS,SamantaKannan}, and its analogue for the Hermitian adjacency matrix appears in \cite{GuoMohar}. The spectrum of a gain cycle is computed in \cite[Theorem~5.1]{Reff}. Using the phase of a leading eigenvector to visualise or rank a digraph goes back to \cite{Fanuel,Cucuringu}. What we add is a precise account of what eigenvector drawings of $\cA(D)$ can and cannot show, and a derivation of the cycle-digraph results of \cite{Sahoo}, with some refinements and corrections, from a single invariant. The main new result is the stability theorem of Section~\ref{sec:stability}. Its proof uses standard perturbation tools, but we are not aware of an earlier deterministic bound of this kind for Hermitian adjacency matrices of digraphs, that is, one that is local in the Perron vector and covers arbitrary sets of reversed arcs.

Section~\ref{sec:prelim} sets up notation and recalls the switching lemma. Balanced digraphs are treated in Section~\ref{sec:balanced}, cycle digraphs in Section~\ref{sec:cycles} and directed cycles in Section~\ref{sec:dcycles}. Section~\ref{sec:degenerate} deals with degenerate eigenspaces and Section~\ref{sec:remedies} with remedies. The stability theorem is proved in Section~\ref{sec:stability}. Section~\ref{sec:end} contains concluding remarks and a description of how the statements were checked numerically.

\section{Preliminaries}\label{sec:prelim}

\subsection{Digraphs}
As in \cite{Sahoo}, $D=(V,E)$ always denotes an oriented graph. Thus $V=\{1,\dots,n\}$, $E\subseteq V\times V$ contains no loops, and $(u,v)\in E$ forces $(v,u)\notin E$. The underlying simple graph is $G=G(D)$, its adjacency matrix is $A(G)$, and $\rho(G)$ is its spectral radius. For adjacent $u,v$ we set
\[
\varepsilon(u,v)=\begin{cases}\phantom{-}1, & (u,v)\in E,\\ -1, & (v,u)\in E,\end{cases}
\]
so that $\varepsilon(v,u)=-\varepsilon(u,v)$.

A step of a walk from $u$ to $v$ is \emph{forward} when $\varepsilon(u,v)=1$ and \emph{backward} otherwise. If $W=(v_0,v_1,\dots,v_k=v_0)$ is a closed walk in $G$, write $f(W)$ and $b(W)$ for its numbers of forward and backward steps. The \emph{net length} of $W$ is
\[
f(W)-b(W)=\sum_{j=1}^k\varepsilon(v_{j-1},v_j).
\]

The directed $m$-cycle $\dC_m$ has vertex set $\Z_m$ and arcs $(i,i+1)$. A homomorphism $D\to\dC_m$ is a map $\ell\colon V\to\Z_m$ with $\ell(v)=\ell(u)+1$ for every arc $(u,v)$. We call $D$ \emph{graded} if some $\ell\colon V\to\Z$ has the same property; such an $\ell$ is a \emph{level function}.

\subsection{The matrices}

\begin{definition}[\cite{Sahoo}]
The \emph{complex adjacency matrix} of $D$ is the $V\times V$ matrix with
\[
\cA(D)_{uv}=\begin{cases}1+i, & (u,v)\in E,\\ 1-i, & (v,u)\in E,\\ 0, & \text{otherwise.}\end{cases}
\]
For $\theta\in\R$, let $H_\theta(D)$ be the $V\times V$ matrix with $H_\theta(D)_{uv}=e^{i\theta\varepsilon(u,v)}$ when $u$ and $v$ are adjacent, and $0$ otherwise.
\end{definition}

Writing $\omega:=e^{i\pi/4}$, we have
\begin{equation}\label{eq:AH}
\cA(D)=\sqrt2\,H_{\pi/4}(D),\qquad \cA(D)_{uv}=\sqrt2\,\omega^{\varepsilon(u,v)}\quad(u\sim v).
\end{equation}

\begin{remark}\label{rem:family}
(a) $H_0(D)=A(G)$.

(b) For oriented graphs, $H_{\pi/2}(D)$ is the Hermitian adjacency matrix of \cite{GuoMohar,LiuLi}, and $H_{\pi/3}(D)$ is the matrix of \cite{Mohar}.

(c) Let $B(D)$ be the ordinary $0/1$ adjacency matrix of $D$. The magnetic Laplacian used in \cite{Fanuel} is $L^{(q)}=\operatorname{Deg}(W_s)-W_s\circ T^{(q)}$, where $W_s=\tfrac12(B(D)+B(D)^{T})$ and $T^{(q)}_{uv}=e^{2\pi i q(b_{uv}-b_{vu})}$. For oriented $D$ one checks that $W_s\circ T^{(q)}=\tfrac12 H_{2\pi q}(D)$, hence $\cA(D)=2\sqrt2\,(W_s\circ T^{(1/8)})$.

(d) Sahoo notes that $\cA(D)/\sqrt2$ is similar to the matrix of \cite{BKP}. Put differently, $\cA(D)/\sqrt2$ is the adjacency matrix of a complex unit gain graph \cite{Reff} on $G$ whose gains are eighth roots of unity.

(e) Let $D^{T}$ be the converse of $D$. Then $H_\theta(D^{T})=\overline{H_\theta(D)}$. Consequently $D$ and $D^{T}$ are cospectral, their eigenvectors are complex conjugates of each other, and each eigenvector drawing of $D^{T}$ is the reflection of the corresponding drawing of $D$ in the real axis.
\end{remark}

\begin{lemma}\label{lem:quadratic}
Let $x\in\C^V$ and write $x_v=|x_v|e^{i\varphi_v}$. Then
\begin{equation}\label{eq:quadratic}
x^*H_\theta(D)\,x=2\sum_{(u,v)\in E}|x_u||x_v|\cos(\varphi_v-\varphi_u+\theta).
\end{equation}
\end{lemma}

\begin{proof}
The arc $(u,v)$ contributes
\[
\overline{x_u}e^{i\theta}x_v+\overline{x_v}e^{-i\theta}x_u=2\operatorname{Re}(\overline{x_u}e^{i\theta}x_v)=2|x_u||x_v|\cos(\varphi_v-\varphi_u+\theta).\qedhere
\]
\end{proof}

Formula~\eqref{eq:quadratic} explains the shape of top eigenvectors. A maximiser of the Rayleigh quotient of $H_\theta(D)$ tries to make $\varphi_v\equiv\varphi_u-\theta$ along each arc $(u,v)$; in other words, each arc would like to be drawn as a clockwise rotation through $\theta$. For $\cA(D)$ the preferred rotation is $\pi/4$.

\subsection{Eigenvector drawings}

\begin{definition}
Let $x\in\C^V$ be nonzero. The \emph{drawing} $\Delta(x)$ puts each vertex $v$ at the point $x_v\in\C$ and draws each arc $(u,v)$ as an arrow from $x_u$ to $x_v$. For $c\in\C\setminus\{0\}$, the drawing $\Delta(cx)$ is obtained from $\Delta(x)$ by a rotation and a scaling, so we regard drawings up to similarity. A drawing is \emph{injective} if $v\mapsto x_v$ is injective.
\end{definition}

When $\lambda$ is a simple eigenvalue, the drawing $\Delta(x)$ for $x$ in the eigenspace $E_\lambda$ is determined by $\lambda$ up to similarity. When $\lambda$ has multiplicity two or more, the drawing depends on which $x$ is chosen (Section~\ref{sec:degenerate}).

\begin{remark}\label{rem:basis}
As $\cA(D)$ is Hermitian, $\C^V$ has an orthonormal basis of eigenvectors of $\cA(D)$. Such a basis is unique up to the phases of its members exactly when the spectrum is simple; otherwise there are infinitely many. The statement in \cite[p.~195]{Sahoo} that a digraph has ``exactly $|V|$'' mutually orthogonal eigenvectors should therefore be read as asserting the existence of an orthonormal eigenbasis. Also, the bases given in \cite[Example~1.1]{Sahoo} for the eigenvalue $0$ are bases but are not orthogonal: $(0,-1,1,0)^{T}$ and $(0,-1,0,1)^{T}$, for example, have inner product $1$.
\end{remark}

\subsection{Twist and balance}

\begin{definition}
The \emph{$\theta$-twist} of a closed walk $W$ is $\Phi_\theta(W):=\theta\,(f(W)-b(W))\in\R/2\pi\Z$. We abbreviate $\Phi(W):=\Phi_{\pi/4}(W)$. The digraph $D$ is \emph{$\theta$-balanced} if $\Phi_\theta(C)=0$ for every cycle $C$ of $G$; reversing the direction of traversal only changes the sign, so this condition is well defined. We say $D$ is \emph{balanced} if it is $\pi/4$-balanced, that is, if the net length of every cycle of $G$ is a multiple of $8$.
\end{definition}

In the language of \cite{Zaslavsky,Reff}, $e^{i\Phi_\theta(W)}$ is the gain of $W$. Equivalently, $e^{i\Phi_\theta(C)}$ is the product of the entries of $H_\theta(D)$ along $C$.

\begin{lemma}[Switching]\label{lem:switch}
Let $G$ be connected and $\theta\in\R$. The following are equivalent:
\begin{enumerate}[label=(\alph*)]
\item $D$ is $\theta$-balanced;
\item there exists $\psi\colon V\to\R$ with $\psi(u)-\psi(v)\equiv\theta\,\varepsilon(u,v)\pmod{2\pi}$ for all adjacent $u,v$;
\item there exists a diagonal unitary matrix $S$ with $H_\theta(D)=S\,A(G)\,S^*$.
\end{enumerate}
The function $\psi$ in (b) is unique up to adding a constant modulo $2\pi$. If $\theta=2\pi/m$ for an integer $m\ge1$, then (a)--(c) are also equivalent to
\begin{enumerate}[label=(\alph*),start=4]
\item there exists a homomorphism $\ell\colon D\to\dC_m$.
\end{enumerate}
In that case one may take $\psi=-(2\pi/m)\ell$, and $\ell$ is unique up to adding a constant in $\Z_m$.
\end{lemma}

\begin{proof}
(b)$\Leftrightarrow$(c). A diagonal unitary matrix has the form $S=\diag(e^{i\psi(v)})$, and $(SA(G)S^*)_{uv}=e^{i(\psi(u)-\psi(v))}$ for adjacent $u,v$ and $0$ otherwise. This agrees with $H_\theta(D)$ entrywise exactly when (b) holds.

(b)$\Rightarrow$(a). Along a closed walk, $\sum_j\theta\varepsilon(v_{j-1},v_j)\equiv\sum_j(\psi(v_{j-1})-\psi(v_j))$, and the right-hand side telescopes to $0$.

(a)$\Rightarrow$(b). Choose a spanning tree $T$ of $G$ with root $r$. Put $\psi(r)=0$ and extend $\psi$ along $T$ so that (b) holds on every tree edge. Now let $\{u,v\}$ be a non-tree edge and let $P$ be the tree path from $v$ to $u$. Adding up (b) along $P$ gives $\psi(v)-\psi(u)\equiv\theta\sum_P\varepsilon$. The fundamental cycle $C=(u,v)+P$ satisfies $\Phi_\theta(C)\equiv\theta\varepsilon(u,v)+\theta\sum_P\varepsilon\equiv0$, so $\psi(u)-\psi(v)\equiv\theta\varepsilon(u,v)$.

If $\psi$ and $\psi'$ both satisfy (b), then $\psi-\psi'$ is constant modulo $2\pi$ across every edge, hence constant on $V$.

Now take $\theta=2\pi/m$. (d)$\Rightarrow$(b): for $(u,v)\in E$ we get $\psi(u)-\psi(v)=\frac{2\pi}{m}(\ell(v)-\ell(u))\equiv\frac{2\pi}{m}$, and this is well defined modulo $2\pi$ because $\ell$ takes values in $\Z_m$. (b)$\Rightarrow$(d): normalise $\psi(r)=0$. By (b) and connectivity, $\psi(v)\in\frac{2\pi}{m}\Z$ modulo $2\pi$ for every $v$, so we may define $\ell(v)\in\Z_m$ through $\psi(v)\equiv-\frac{2\pi}{m}\ell(v)$. For $(u,v)\in E$ this gives $\frac{2\pi}{m}(\ell(v)-\ell(u))\equiv\frac{2\pi}{m}\pmod{2\pi}$, that is, $\ell(v)=\ell(u)+1$ in $\Z_m$. Uniqueness of $\ell$ follows from uniqueness of $\psi$.
\end{proof}

Lemma~\ref{lem:switch} is the standard switching argument for gain graphs \cite{Zaslavsky,Reff}, written out for $H_\theta$. Part~(d) is the familiar fact that $D\to\dC_m$ exists if and only if $m$ divides the net length of every cycle of $G$ (see \cite{HellNesetril}). Some immediate consequences: every directed tree is $\theta$-balanced for every $\theta$; a digraph is $\theta$-balanced for all $\theta$ if and only if it is graded, which happens if and only if $f(C)=b(C)$ for every cycle $C$; and $D$ is balanced if and only if $D\to\dC_8$.

\section{Balanced digraphs: the top eigenvector is a level map}\label{sec:balanced}

The following inequality and its equality case are known for complex unit gain graphs; see \cite{MKS} and \cite[Corollary~4.5]{SamantaKannan}. We include a short proof, since the equality case is used throughout the rest of the paper.

\begin{theorem}\label{thm:bound}
Let $D$ be an oriented graph with connected underlying graph $G$, and let $\theta\in\R$. Then $\lambda_1(H_\theta(D))\le\rho(G)$, with equality if and only if $D$ is $\theta$-balanced. In particular
\[
\lambda_1(\cA(D))\le\sqrt2\,\rho(G),
\]
with equality if and only if $D$ has a homomorphism to $\dC_8$. When equality holds, $\lambda_1(\cA(D))$ is a simple eigenvalue.
\end{theorem}

\begin{proof}
Let $x$ be a unit eigenvector for $\lambda_1=\lambda_1(H_\theta(D))$, and let $|x|$ be the vector of moduli of its entries. By Lemma~\ref{lem:quadratic},
\[
\lambda_1=x^*H_\theta(D)x\le2\sum_{(u,v)\in E}|x_u||x_v|=|x|^{T}A(G)|x|\le\rho(G).
\]
Suppose that equality holds throughout. Then $|x|$ is a Perron vector of $G$, which is entrywise positive because $G$ is connected, and every cosine in \eqref{eq:quadratic} equals $1$. Hence $\varphi_v\equiv\varphi_u-\theta$ for each arc $(u,v)$, so $\psi:=\varphi$ satisfies Lemma~\ref{lem:switch}(b). Conversely, if $D$ is $\theta$-balanced, then Lemma~\ref{lem:switch}(c) makes $H_\theta(D)$ unitarily similar to $A(G)$, so $\lambda_1(H_\theta(D))=\rho(G)$, and this eigenvalue is simple by the Perron--Frobenius theorem. The statements about $\cA(D)$ follow from \eqref{eq:AH} together with Lemma~\ref{lem:switch}(d) for $m=8$.
\end{proof}

\begin{theorem}[Level map]\label{thm:level}
Let $D$ be an oriented graph with connected underlying graph $G$, let $\ell\colon D\to\dC_8$ be a homomorphism, and put $S_\ell:=\diag(\omega^{-\ell(v)})_{v\in V}$.
\begin{enumerate}[label=(\alph*)]
\item $\cA(D)=\sqrt2\,S_\ell A(G)S_\ell^*$. Hence $\Spec\cA(D)=\sqrt2\,\Spec A(G)$, multiplicities included.
\item $x$ is an eigenvector of $\cA(D)$ for $\lambda$ if and only if $x=S_\ell y$ for some eigenvector $y$ of $A(G)$ for $\lambda/\sqrt2$.
\item The eigenvalue $\lambda_1(\cA(D))=\sqrt2\,\rho(G)$ is simple, and its eigenvectors are the nonzero multiples of
\[
x^{\mathrm{top}}_v=\omega^{-\ell(v)}p_v\qquad(v\in V),
\]
where $p>0$ is the Perron vector of $G$.
\item If $\lambda$ is a simple eigenvalue and $x\in E_\lambda\setminus\{0\}$, then after multiplying $x$ by a suitable unit scalar we have $x_v\in\R\,\omega^{-\ell(v)}$ for every $v$. So $\Delta(x)$ lies on the union of the four lines $\R$, $\R\omega$, $\R\omega^2$, $\R\omega^3$ through the origin.
\end{enumerate}
\end{theorem}

\begin{proof}
Part (a) is Lemma~\ref{lem:switch} with $\theta=\pi/4$, $m=8$ and $\psi=-\frac\pi4\ell$, combined with \eqref{eq:AH}. Part (b) follows at once from (a), and (c) follows from (b) and the Perron--Frobenius theorem. For (d), note that $A(G)$ is real symmetric, so an eigenvector $y$ for a simple eigenvalue is a scalar multiple of a real vector; and $x=S_\ell y$. Since $\omega^4=-1$, the lines $\R\omega^{-j}$, $j\in\Z_8$, are only four in number.
\end{proof}

\begin{corollary}\label{cor:levelmap}
In the setting of Theorem~\ref{thm:level}, let $x=x^{\mathrm{top}}$.
\begin{enumerate}[label=(\alph*)]
\item $\Delta(x)$ places $v$ at the point with polar coordinates $(p_v,-\pi\ell(v)/4)$. In other words, it is $\ell$ followed by the regular octagon, stretched radially by the Perron vector.
\item $x_u=x_v$ if and only if $\ell(u)=\ell(v)$ in $\Z_8$ and $p_u=p_v$.
\item Each arc $(u,v)$ is drawn as a clockwise turn through exactly $\pi/4$: $\arg(x_v/x_u)=-\pi/4$.
\item Up to similarity, $\Delta(x)$ is determined by $\ell$, which can be found from $D$ by breadth-first search, and by $p$, which depends only on $G$. In the other direction, $G$ and $\Delta(x)$ together determine $D$.
\end{enumerate}
\end{corollary}

\begin{proof}
Parts (a)--(c) follow from Theorem~\ref{thm:level}(c), because the eight values $\omega^{-j}$, $j\in\Z_8$, are distinct. For (d): by Lemma~\ref{lem:switch}, $\ell$ is unique up to an additive constant, and shifting $\ell$ by a constant rotates the drawing. Conversely, since $p>0$, the angles in $\Delta(x)$ give $\ell$ modulo $8$. For each edge $\{u,v\}$ exactly one of $\ell(v)-\ell(u)\equiv1$ and $\ell(v)-\ell(u)\equiv-1\pmod 8$ holds, and this tells us how the edge is oriented.
\end{proof}

Parts (c) and (d) of Corollary~\ref{cor:levelmap} make precise the observation in \cite[Section~5]{Sahoo} that the arguments of the top eigenvector reveal the orientations of edges. Part (b), on the other hand, shows that the drawing is a quotient. It cannot separate two vertices that share a level and a centrality value, and levels differing by a multiple of $8$ land on the same ray.

\begin{corollary}[Directed trees]\label{cor:trees}
Every directed tree $T$ is balanced. Consequently $\Spec\cA(T)=\sqrt2\,\Spec A(G(T))$ for every orientation of the tree $G(T)$ \cite[Theorem~4.1, Observation~4.2]{Sahoo}. The moduli of the entries of the top eigenvector form the Perron vector of $G(T)$, and $\arg x_v-\arg x_u=-\pi/4$ for every arc $(u,v)$ \cite[Section~5]{Sahoo}. The same holds for $H_\theta$ and every $\theta$; for $\theta=\pi/2$ this is the switching equivalence of oriented forests \cite{GuoMohar,LiuLi}.
\end{corollary}

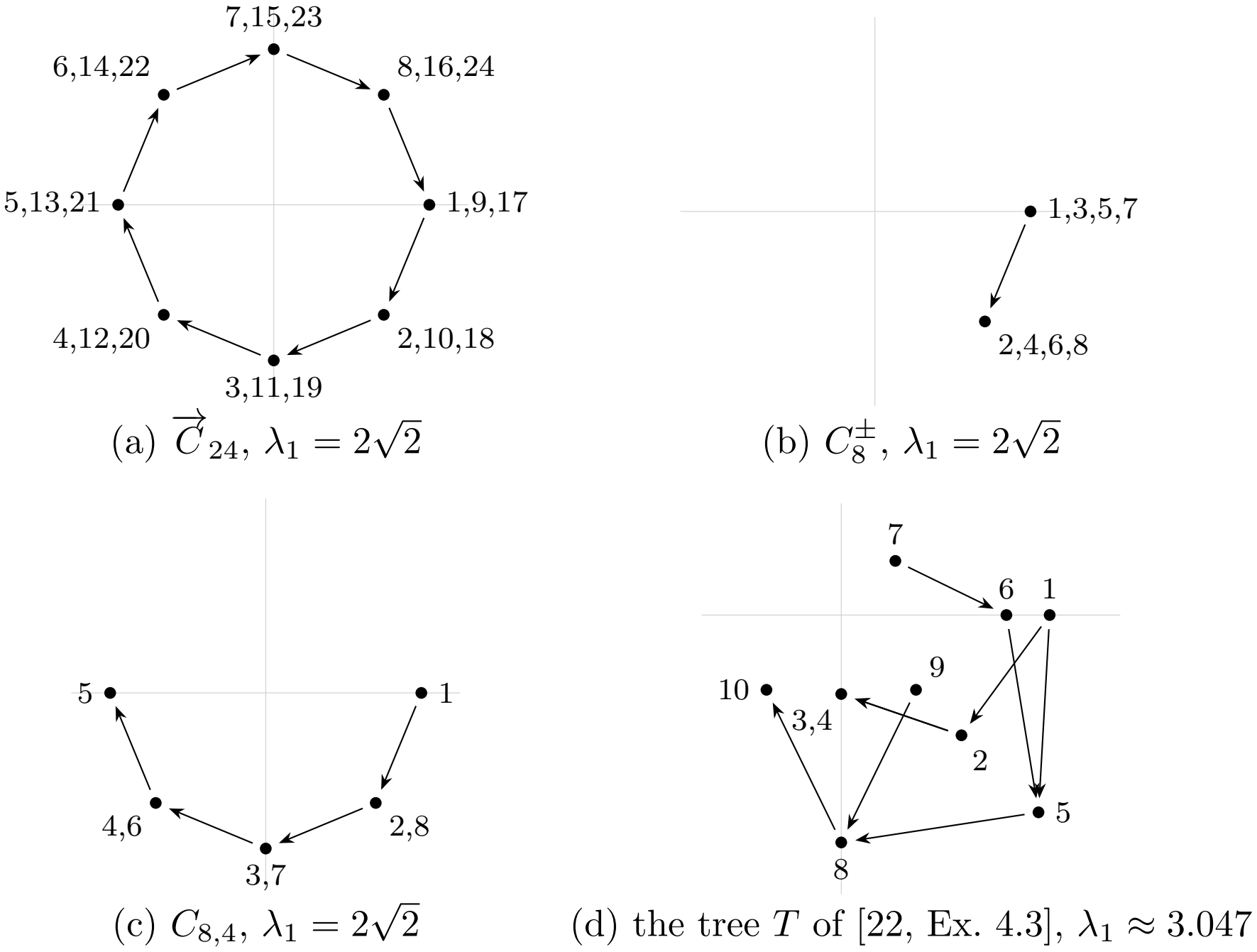
\begin{figure}[t]
\centering
\begin{tabular}{cc}
\begin{tikzpicture}[scale=1.45]
\draw[gray!40,very thin] (-1.25,0)--(1.25,0); \draw[gray!40,very thin] (0,-1.25)--(0,1.25);
\node[circle,fill=black,inner sep=1.1pt,label={[font=\scriptsize,inner sep=1pt,label distance=1.5pt]0:1,9,17}] (p0) at (1.000,0.000) {};
\node[circle,fill=black,inner sep=1.1pt,label={[font=\scriptsize,inner sep=1pt,label distance=1.5pt]-45:2,10,18}] (p1) at (0.707,-0.707) {};
\node[circle,fill=black,inner sep=1.1pt,label={[font=\scriptsize,inner sep=1pt,label distance=1.5pt]-90:3,11,19}] (p2) at (0.000,-1.000) {};
\node[circle,fill=black,inner sep=1.1pt,label={[font=\scriptsize,inner sep=1pt,label distance=1.5pt]-135:4,12,20}] (p3) at (-0.707,-0.707) {};
\node[circle,fill=black,inner sep=1.1pt,label={[font=\scriptsize,inner sep=1pt,label distance=1.5pt]-180:5,13,21}] (p4) at (-1.000,-0.000) {};
\node[circle,fill=black,inner sep=1.1pt,label={[font=\scriptsize,inner sep=1pt,label distance=1.5pt]135:6,14,22}] (p5) at (-0.707,0.707) {};
\node[circle,fill=black,inner sep=1.1pt,label={[font=\scriptsize,inner sep=1pt,label distance=1.5pt]90:7,15,23}] (p6) at (-0.000,1.000) {};
\node[circle,fill=black,inner sep=1.1pt,label={[font=\scriptsize,inner sep=1pt,label distance=1.5pt]45:8,16,24}] (p7) at (0.707,0.707) {};
\draw[-{Stealth[length=4pt]},shorten >=2pt,shorten <=2pt] (p0) -- (p1);
\draw[-{Stealth[length=4pt]},shorten >=2pt,shorten <=2pt] (p1) -- (p2);
\draw[-{Stealth[length=4pt]},shorten >=2pt,shorten <=2pt] (p2) -- (p3);
\draw[-{Stealth[length=4pt]},shorten >=2pt,shorten <=2pt] (p3) -- (p4);
\draw[-{Stealth[length=4pt]},shorten >=2pt,shorten <=2pt] (p4) -- (p5);
\draw[-{Stealth[length=4pt]},shorten >=2pt,shorten <=2pt] (p5) -- (p6);
\draw[-{Stealth[length=4pt]},shorten >=2pt,shorten <=2pt] (p6) -- (p7);
\draw[-{Stealth[length=4pt]},shorten >=2pt,shorten <=2pt] (p7) -- (p0);
\end{tikzpicture}
&
\begin{tikzpicture}[scale=1.45]
\draw[gray!40,very thin] (-1.25,0)--(1.25,0); \draw[gray!40,very thin] (0,-1.25)--(0,1.25);
\node[circle,fill=black,inner sep=1.1pt,label={[font=\scriptsize,inner sep=1pt,label distance=1.5pt]0:1,3,5,7}] (a) at (1.000,0.000) {};
\node[circle,fill=black,inner sep=1.1pt,label={[font=\scriptsize,inner sep=1pt,label distance=1.5pt]-45:2,4,6,8}] (b) at (0.707,-0.707) {};
\draw[-{Stealth[length=4pt]},shorten >=2pt,shorten <=2pt] (a) -- (b);
\end{tikzpicture}
\\[-2pt]
\small (a) $\dC_{24}$, $\lambda_1=2\sqrt2$ & \small (b) $C^{\pm}_8$, $\lambda_1=2\sqrt2$\\[8pt]
\begin{tikzpicture}[scale=1.45]
\draw[gray!40,very thin] (-1.25,0)--(1.25,0); \draw[gray!40,very thin] (0,-1.25)--(0,1.25);
\node[circle,fill=black,inner sep=1.1pt,label={[font=\scriptsize,inner sep=1pt,label distance=1.5pt]0:1}] (q0) at (1.000,0.000) {};
\node[circle,fill=black,inner sep=1.1pt,label={[font=\scriptsize,inner sep=1pt,label distance=1.5pt]-45:2,8}] (q1) at (0.707,-0.707) {};
\node[circle,fill=black,inner sep=1.1pt,label={[font=\scriptsize,inner sep=1pt,label distance=1.5pt]-90:3,7}] (q2) at (0.000,-1.000) {};
\node[circle,fill=black,inner sep=1.1pt,label={[font=\scriptsize,inner sep=1pt,label distance=1.5pt]-135:4,6}] (q3) at (-0.707,-0.707) {};
\node[circle,fill=black,inner sep=1.1pt,label={[font=\scriptsize,inner sep=1pt,label distance=1.5pt]-180:5}] (q4) at (-1.000,-0.000) {};
\draw[-{Stealth[length=4pt]},shorten >=2pt,shorten <=2pt] (q0) -- (q1);
\draw[-{Stealth[length=4pt]},shorten >=2pt,shorten <=2pt] (q1) -- (q2);
\draw[-{Stealth[length=4pt]},shorten >=2pt,shorten <=2pt] (q2) -- (q3);
\draw[-{Stealth[length=4pt]},shorten >=2pt,shorten <=2pt] (q3) -- (q4);
\end{tikzpicture}
&
\begin{tikzpicture}[scale=2.6]
\draw[gray!40,very thin] (-0.5,0)--(1.0,0); \draw[gray!40,very thin] (0,-1.0)--(0,0.4);
\node[circle,fill=black,inner sep=1.1pt,label={[font=\scriptsize,inner sep=1pt,label distance=1.5pt]90:1}] (t1) at (0.747,0.000) {};
\node[circle,fill=black,inner sep=1.1pt,label={[font=\scriptsize,inner sep=1pt,label distance=1.5pt]300:2}] (t2) at (0.431,-0.431) {};
\node[circle,fill=black,inner sep=1.1pt,label={[font=\scriptsize,inner sep=1pt,label distance=1.5pt]250:3,4}] (t3) at (0.000,-0.283) {};
\node[circle,fill=black,inner sep=1.1pt,label={[font=\scriptsize,inner sep=1pt,label distance=1.5pt]0:5}] (t5) at (0.707,-0.707) {};
\node[circle,fill=black,inner sep=1.1pt,label={[font=\scriptsize,inner sep=1pt,label distance=1.5pt]90:6}] (t6) at (0.592,0.000) {};
\node[circle,fill=black,inner sep=1.1pt,label={[font=\scriptsize,inner sep=1pt,label distance=1.5pt]90:7}] (t7) at (0.194,0.194) {};
\node[circle,fill=black,inner sep=1.1pt,label={[font=\scriptsize,inner sep=1pt,label distance=1.5pt]270:8}] (t8) at (0.000,-0.815) {};
\node[circle,fill=black,inner sep=1.1pt,label={[font=\scriptsize,inner sep=1pt,label distance=1.5pt]45:9}] (t9) at (0.268,-0.268) {};
\node[circle,fill=black,inner sep=1.1pt,label={[font=\scriptsize,inner sep=1pt,label distance=1.5pt]180:10}] (t10) at (-0.268,-0.268) {};
\draw[-{Stealth[length=4pt]},shorten >=2pt,shorten <=2pt] (t1) -- (t2);
\draw[-{Stealth[length=4pt]},shorten >=2pt,shorten <=2pt] (t2) -- (t3);
\draw[-{Stealth[length=4pt]},shorten >=2pt,shorten <=2pt] (t2) -- (t3);
\draw[-{Stealth[length=4pt]},shorten >=2pt,shorten <=2pt] (t1) -- (t5);
\draw[-{Stealth[length=4pt]},shorten >=2pt,shorten <=2pt] (t6) -- (t5);
\draw[-{Stealth[length=4pt]},shorten >=2pt,shorten <=2pt] (t7) -- (t6);
\draw[-{Stealth[length=4pt]},shorten >=2pt,shorten <=2pt] (t5) -- (t8);
\draw[-{Stealth[length=4pt]},shorten >=2pt,shorten <=2pt] (t9) -- (t8);
\draw[-{Stealth[length=4pt]},shorten >=2pt,shorten <=2pt] (t8) -- (t10);
\end{tikzpicture}
\\[-2pt]
\small (c) $C_{8,4}$, $\lambda_1=2\sqrt2$ & \small (d) the tree $T$ of \cite[Ex.~4.3]{Sahoo}, $\lambda_1\approx3.047$
\end{tabular}
\caption{Top eigenvectors of $\cA(D)$ for the examples of \cite{Sahoo}, plotted in the complex plane and scaled so that $x_1>0$. A label lists all vertices drawn at that point. (a) The directed $24$-cycle: its $24$ vertices occupy only $8$ points, and every arrow stands for three arcs. (b) The even alternating cycle: all sources go to one point and all sinks to another. (c) The half colliding cycle: the two directed paths from $1$ to $5$ are folded onto each other. (d) The directed tree $T$: a radial level map in which the twins $3$ and $4$ coincide.}
\label{fig:examples}
\end{figure}

\begin{proposition}[Twins]\label{prop:twins}
Let $M$ be a Hermitian matrix indexed by $V$, and suppose that the rows of $u\neq v$ in $M$ are identical. Then $x_u=x_v$ for every eigenvector $x$ of $M$ with nonzero eigenvalue, and $e_u-e_v\in\ker M$. For $M=H_\theta(D)$, the rows of $u$ and $v$ coincide if and only if $u$ and $v$ have the same out-neighbours and the same in-neighbours; such $u,v$ are necessarily non-adjacent.
\end{proposition}

\begin{proof}
If $Mx=\lambda x$ and $\lambda\neq0$, then $\lambda x_u=(Mx)_u=(Mx)_v=\lambda x_v$. The columns of a Hermitian matrix are the conjugate transposes of its rows, so columns $u$ and $v$ also agree, and $M(e_u-e_v)=0$.
\end{proof}

\begin{example}[The examples of \cite{Sahoo}, revisited]\label{ex:sahoo}
Each of the four digraphs below is balanced, so Corollary~\ref{cor:levelmap} describes its top drawing completely; see Figure~\ref{fig:examples}. The eigenvectors agree with those computed in \cite[Examples~3.6 and 4.3]{Sahoo}.
\begin{enumerate}[label=(\alph*),leftmargin=*]
\item The directed tree $T$ of \cite[Example~4.3]{Sahoo} has arcs $(1,2)$, $(2,3)$, $(2,4)$, $(1,5)$, $(6,5)$, $(7,6)$, $(5,8)$, $(9,8)$, $(8,10)$ and levels $\ell=(0,1,2,2,1,0,-1,2,1,3)$. Its top eigenvalue is $\sqrt2\,\rho(T)\approx3.047$. Normalising so that $p_1=1$, the Perron vector is
\[
p\approx(1,\,0.816,\,0.379,\,0.379,\,1.339,\,0.792,\,0.368,\,1.092,\,0.507,\,0.507),
\]
which matches \cite{Sahoo} up to rounding. The arguments are $-\pi\ell/4$, as in \cite[Figure~3]{Sahoo}. Vertices $3$ and $4$ are twins and therefore coincide (Proposition~\ref{prop:twins}). Vertices $2,5,9$ lie on the ray at angle $-\pi/4$, and vertices $1,6$ on the ray at angle $0$. The levels span a range of $4<8$, so there is no aliasing.
\item The even alternating cycle $C^{\pm}_n$ ($n$ even) has $f=b=n/2$. It is graded: odd vertices (the sources) have level $0$ and even vertices (the sinks) have level $1$. The Perron vector of a cycle is constant, so the top drawing consists of just two points.
\item The half colliding cycle $C_{n,n/2}$ ($n$ even) is graded, with $\ell(j)=j-1$ for $1\le j\le n/2+1$ and $\ell(n+2-j)=\ell(j)$ for $2\le j\le n/2$. So $j$ and $n+2-j$ are drawn at the same point, and the two directed paths fold onto one another. If $16\mid n$, the source $1$ and the sink $n/2+1$ have levels $0$ and $n/2\equiv0\pmod8$, so these two coincide as well.
\item The proper cycle $\dC_n$ with $8\mid n$ is balanced (though not graded), with $\ell(j)=j-1\bmod 8$. Its top drawing has $8$ points, each carrying $n/8$ vertices.
\end{enumerate}
\end{example}

\section{Cycle digraphs: one twist parameter}\label{sec:cycles}

In this section $D$ is a cycle digraph on $\{1,\dots,n\}$, $n\ge3$, in the sense of \cite{Sahoo}; that is, $G$ is the cycle $1\sim2\sim\cdots\sim n\sim1$. Put $\varepsilon_j:=\varepsilon(j,j+1)$, where $n+1:=1$, and let $f$ and $b$ be the numbers of forward and backward edges. Thus $f+b=n$, in agreement with the conventions of \cite{Sahoo}. For $1\le j\le n$ let $f_j$ and $b_j$ count the forward and backward edges among $\{1,2\},\dots,\{j-1,j\}$. The \emph{twist} of $D$ is
\[
\Phi(D):=\frac\pi4\sum_{j=1}^n\varepsilon_j=\frac\pi4(f-b)=\frac\pi4(n-2b),
\]
the twist of the cycle traversed as $1\to2\to\cdots\to n\to1$. We let $\Phibar(D)\in[0,\pi]$ denote the distance from $\Phi(D)$ to $2\pi\Z$.

The spectrum in the next theorem is the case $\xi=e^{i\Phi(D)}$ of Reff's formula for gain cycles \cite[Theorem~5.1]{Reff}. We give the eigenvectors explicitly, since they are what gets drawn.

\begin{theorem}\label{thm:cycle}
Choose $\alpha\in\R$ with $n\alpha\equiv\Phi(D)\pmod{2\pi}$. For $k=0,\dots,n-1$ let $\beta_k:=\alpha+2\pi k/n$ and
\[
x^{(k)}_j:=\exp\Bigl(i\Bigl[(j-1)\beta_k-\frac\pi4(f_j-b_j)\Bigr]\Bigr)\qquad(1\le j\le n).
\]
Then $\cA(D)x^{(k)}=2\sqrt2\cos(\beta_k)\,x^{(k)}$, and the vectors $x^{(0)},\dots,x^{(n-1)}$ are pairwise orthogonal. In particular
\[
\Spec\cA(D)=\{2\sqrt2\cos\beta_k: k=0,\dots,n-1\}.
\]
\end{theorem}

\begin{proof}
Let $\psi_j:=(j-1)\alpha-\frac\pi4(f_j-b_j)$ and $S:=\diag(e^{i\psi_j})$. For $1\le j\le n-1$ we have $\psi_{j+1}-\psi_j=\alpha-\frac\pi4\varepsilon_j$. Also $\psi_n+\alpha-\frac\pi4\varepsilon_n=n\alpha-\Phi(D)\equiv0=\psi_1$, so $\psi_{j+1}-\psi_j\equiv\alpha-\frac\pi4\varepsilon_j$ holds for all $j$ with indices read modulo $n$. Therefore
\[
(S^*H_{\pi/4}(D)S)_{j,j+1}=e^{i(\psi_{j+1}-\psi_j+\pi\varepsilon_j/4)}=e^{i\alpha},
\]
and $H_{\pi/4}(D)=S(e^{i\alpha}P+e^{-i\alpha}P^{T})S^*$, where $P$ is the cyclic permutation matrix with $P_{j,j+1}=1$. The Fourier vectors $z^{(k)}_j=e^{2\pi ik(j-1)/n}$ satisfy $Pz^{(k)}=e^{2\pi ik/n}z^{(k)}$, hence $(e^{i\alpha}P+e^{-i\alpha}P^{T})z^{(k)}=2\cos(\beta_k)z^{(k)}$. As $x^{(k)}=Sz^{(k)}$ and $\cA(D)=\sqrt2H_{\pi/4}(D)$, the eigenvalue equation follows. Orthogonality holds because $S$ is unitary and the Fourier vectors are orthogonal.
\end{proof}

\paragraph{Comparison with \cite{Sahoo}.} Taking $\alpha=\Phi(D)/n=(n-2b)\pi/(4n)$ gives $\beta_k=(4k-b)\pi/(2n)+\pi/4$, which is \cite[Theorem~3.2]{Sahoo}; the special case $b=0$ is \cite[Theorem~3.1]{Sahoo}. Since $j-1=f_j+b_j$, the exponent in $x^{(k)}_j$ can be written as $f_j(\beta_k-\pi/4)+b_j(\beta_k+\pi/4)=f_j\theta_1+b_j\theta_2$ with $\theta_1=(4k-b)\pi/(2n)$ and $\theta_2=\theta_1+\pi/2$; this is \cite[Theorem~3.7]{Sahoo}. The diagonal change of basis $S$ is the reason why the spectrum depends only on $b$, and in fact only on $\Phi(D)$.

For $\Phi\in\R$ write $M_n(\Phi)$ for the multiset $\{2\sqrt2\cos((\Phi+2\pi k)/n):0\le k<n\}$. Theorem~\ref{thm:cycle} says that $\Spec\cA(D)=M_n(\Phi(D))$. The next three results use nothing but this formula.

\begin{corollary}\label{cor:lambda1}
$\lambda_1(\cA(D))=2\sqrt2\cos(\Phibar(D)/n)$. In particular $\lambda_1(\cA(D))=2\sqrt2$ if and only if $\Phi(D)\equiv0$, that is, $n\equiv2b\pmod8$ \cite[Theorem~3.8]{Sahoo}. Equivalently, $D\to\dC_8$ (Theorem~\ref{thm:bound} with $\rho(C_n)=2$).
\end{corollary}

\begin{proof}
Let $\widetilde\Phi\in(-\pi,\pi]$ represent $\Phi(D)$ and take $\alpha=\widetilde\Phi/n$, so that $|\alpha|=\Phibar/n\le\pi/n$. The points $\beta_k=\alpha+2\pi k/n$ are spaced $2\pi/n$ apart and $|\alpha|$ is at most half this spacing, so $\beta_0=\alpha$ is the point of the circle closest to $0$. Hence $\max_k\cos\beta_k=\cos(\Phibar/n)$.
\end{proof}

\begin{table}[t]
\centering
\caption{Spectral type of a cycle digraph on $n$ vertices with $b$ backward edges, according to the twist $\Phi=(n-2b)\pi/4$.}
\label{tab:types}
\small
\begin{tabular}{@{}lllll@{}}
\toprule
$n-2b \bmod 8$ & $\Phi\bmod 2\pi$ & $\lambda_1(\cA(D))$ & multiplicities & top eigenvector\\
\midrule
$0$ & $0$ & $2\sqrt2$ & $\pm2\sqrt2$ simple, others double & level map (Thm.~\ref{thm:level})\\
$4$ & $\pi$ & $2\sqrt2\cos(\pi/n)$ & all double & not determined (Cor.~\ref{cor:degcycle})\\
$\pm1,\pm2,\pm3$ & otherwise & $2\sqrt2\cos(\Phibar/n)$ & all simple & unique up to scalar\\
\bottomrule
\end{tabular}
\end{table}

\begin{corollary}[Cospectrality]\label{cor:cospectral}
Let $D,D'$ be cycle digraphs on $n$ vertices with $b$ and $b'$ backward edges. The following are equivalent:
\begin{enumerate}[label=(\roman*)]
\item $D$ and $D'$ are $\cA$-cospectral;
\item $\lambda_1(\cA(D))=\lambda_1(\cA(D'))$;
\item $\Phi(D')\equiv\pm\Phi(D)\pmod{2\pi}$;
\item $b'\equiv b\pmod4$ or $b+b'\equiv n\pmod4$.
\end{enumerate}
\end{corollary}

\begin{proof}
We first show that, for real $\Phi_1,\Phi_2$, $M_n(\Phi_1)=M_n(\Phi_2)$ holds if and only if $\Phi_2\equiv\pm\Phi_1$. If $\Phi_2\equiv\Phi_1$ there is nothing to prove. If $\Phi_2\equiv-\Phi_1$, then $\cos((-\Phi_1+2\pi k)/n)=\cos((\Phi_1+2\pi(n-k))/n)$, so the multisets again agree. Conversely, equal multisets have equal maxima, so the proof of Corollary~\ref{cor:lambda1} gives $\cos(\Phibar_1/n)=\cos(\Phibar_2/n)$. Since $\Phibar_i/n\in[0,\pi/n]$, this forces $\Phibar_1=\Phibar_2$, i.e.\ $\Phi_2\equiv\pm\Phi_1$.

This claim is (i)$\Leftrightarrow$(iii), and (i)$\Rightarrow$(ii) is trivial. If (ii) holds then $\Phibar(D)=\Phibar(D')$ by Corollary~\ref{cor:lambda1}, which is (iii). Finally, $\Phi(D')-\Phi(D)=\frac\pi2(b-b')$ and $\Phi(D')+\Phi(D)=\frac\pi2(n-b-b')$, and these identities give (iii)$\Leftrightarrow$(iv).
\end{proof}

\begin{corollary}[Counter-spectrality]\label{cor:counter}
Let $D,D'$ be as in Corollary~\ref{cor:cospectral}.
\begin{enumerate}[label=(\alph*)]
\item If $n$ is even, then $\Spec\cA(D)=-\Spec\cA(D)$.
\item If $n$ is odd, then $\Spec\cA(D')=-\Spec\cA(D)$ if and only if $\Phi(D')\equiv\pi\pm\Phi(D)$, that is, $n-2b'\equiv4\pm(n-2b)\pmod8$. Moreover, two cycle digraphs of the same odd order are always either cospectral or counter-spectral, and never both.
\end{enumerate}
\end{corollary}

\begin{proof}
Because $-2\sqrt2\cos\beta=2\sqrt2\cos(\beta+\pi)$ and $n(\beta_k+\pi)\equiv\Phi+n\pi$, we have $-\Spec\cA(D)=M_n(\Phi(D)+n\pi)$. By the claim in the proof of Corollary~\ref{cor:cospectral}, $\Spec\cA(D')=-\Spec\cA(D)$ if and only if $\Phi(D')\equiv\pm(\Phi(D)+n\pi)$. When $n$ is even, $n\pi\equiv0$, and (a) follows by taking $D'=D$. When $n$ is odd, $n\pi\equiv\pi$ and $\pm(\Phi+\pi)\equiv\pi\pm\Phi$. Moreover $n-2b$ is then odd, so $\Phi(D)\in\{\pm\pi/4,\pm3\pi/4\}$. The sets $\{\Phi,-\Phi\}$ and $\{\pi+\Phi,\pi-\Phi\}$ partition this four-element set, so $\Phi(D')$ satisfies exactly one of the two alternatives.
\end{proof}

Part (b) of Corollary~\ref{cor:counter} sharpens \cite[Observation~3.4]{Sahoo}. Part (a) also follows from bipartiteness \cite{BarikSahoo}.

\begin{proposition}[Multiplicities]\label{prop:mult}
Let $D$ be a cycle digraph on $n$ vertices.
\begin{enumerate}[label=(\roman*)]
\item If $\Phi(D)\not\equiv0,\pi$, all eigenvalues of $\cA(D)$ are simple. In particular every cycle digraph of odd order has simple spectrum.
\item If $\Phi(D)\equiv0$, that is, $n-2b\equiv0\pmod8$ (so $n$ is even), then $\pm2\sqrt2$ are simple eigenvalues and every other eigenvalue has multiplicity $2$.
\item If $\Phi(D)\equiv\pi$, that is, $n-2b\equiv4\pmod8$ (so $n$ is even), then every eigenvalue has multiplicity $2$.
\end{enumerate}
\end{proposition}

\begin{proof}
Let $\Gamma=\{\beta\in\R/2\pi\Z: n\beta\equiv\Phi(D)\}$. This set has $n$ elements and $\Spec\cA(D)=\{2\sqrt2\cos\beta:\beta\in\Gamma\}$. Two distinct points $\beta,\beta'$ satisfy $\cos\beta=\cos\beta'$ if and only if $\beta'=-\beta$ and $\beta\notin\{0,\pi\}$. The set $-\Gamma=\{\beta:n\beta\equiv-\Phi\}$ equals $\Gamma$ when $2\Phi\equiv0$ and is disjoint from $\Gamma$ otherwise, which proves the first statement of (i). If $\Gamma=-\Gamma$, each $\beta\in\Gamma\setminus\{0,\pi\}$ is paired with $-\beta\in\Gamma$. Here $0\in\Gamma$ if and only if $\Phi\equiv0$, and $\pi\in\Gamma$ if and only if $n\pi\equiv\Phi$. For odd $n$, $\Phi$ is an odd multiple of $\pi/4$, so case (i) applies. For even $n$ we have $0\in\Gamma\Leftrightarrow\pi\in\Gamma\Leftrightarrow\Phi\equiv0$, which gives (ii) and (iii).
\end{proof}

\paragraph{Comparison with \cite{Sahoo}.} \cite[Theorem~3.8]{Sahoo} is the case $\Phi\equiv0$ of Corollary~\ref{cor:lambda1}. \cite[Observation~3.5]{Sahoo} assumes $n=2n_0$ and $b=n_0-2t$ with $t$ odd; then $n-2b=4t\equiv4\pmod8$, so $\Phi\equiv\pi$. By Proposition~\ref{prop:mult}(iii), the cycle digraphs all of whose eigenvalues are double are exactly these, together with the digraphs obtained from them by reversing every arc ($b\mapsto n-b$).

\begin{remark}\label{rem:sahoo38}
In the proof of \cite[Theorem~3.8]{Sahoo}, the solutions of the second equation should be $(k,b)=(n-q+s,\,r+4s)$ for $0\le s\le q-1$. The other values of $b$ listed in the statement already occur in the first family, so the set stated there is correct; in our notation it is $\{b: n-2b\equiv0\pmod8\}$.
\end{remark}

\section{Drawings of directed cycles}\label{sec:dcycles}

Let $\dC_n$ be the proper cycle with arcs $(j,j+1)$, indices modulo $n$, so that $b=0$ and $\Phi=n\pi/4$. With $\alpha=\pi/4$ in Theorem~\ref{thm:cycle} we get the Fourier vectors
\[
x^{(k)}_j=e^{2\pi ik(j-1)/n},\qquad \mu_k=2\sqrt2\cos\Bigl(\frac{2\pi k}{n}+\frac\pi4\Bigr)\qquad(0\le k<n),
\]
as in \cite[Theorem~3.1]{Sahoo}. To avoid confusion with $\lambda_1$, the largest eigenvalue, we write $\mu_k$ for the eigenvalue belonging to $x^{(k)}$.

\begin{proposition}\label{prop:dcycle}
For the directed cycle $\dC_n$ the following hold.
\begin{enumerate}[label=(\alph*)]
\item With the convention $\gcd(n,0)=n$, the drawing $\Delta(x^{(k)})$ has $n/\gcd(n,k)$ distinct points, each carrying $\gcd(n,k)$ vertices. These points form the regular $n$-gon if and only if $\gcd(n,k)=1$, and the arcs are sides of that polygon if and only if $k\equiv\pm1$ modulo~$n$.
\item Traversed in arc order, the regular polygon is drawn clockwise by the eigenvector for $\mu_{n-1}=2\sqrt2\cos(\pi/4-2\pi/n)$ and anticlockwise by the one for $\mu_1=2\sqrt2\cos(\pi/4+2\pi/n)$.
\item Suppose $n\not\equiv4\pmod8$ and let $r$ be the integer nearest to $n/8$. Then the largest eigenvalue is simple and equals $\mu_k$ for $k\equiv-r\pmod n$, with eigenvector $e^{-2\pi ir(j-1)/n}$. Its drawing winds $r$ times clockwise around the origin and has $n/\gcd(n,r)$ distinct points. It is the regular $n$-gon in arc order if and only if $r=1$, that is, $5\le n\le11$; for $n=3$ it is constant. If $n\equiv4\pmod8$, the largest eigenvalue has multiplicity $2$.
\item For $n\ge8$, the number $N_n$ of eigenvalues strictly larger than $\mu_{n-1}$ satisfies $n/4-3\le N_n\le n/4-1$. Moreover $\mu_{n-1}\to2$, while the largest eigenvalue tends to $2\sqrt2$.
\item If $4\mid n$ and $n\ne8$, then $\mu_{n-1}$ has multiplicity $2$, and its eigenspace is spanned by $x^{(n-1)}$ and $x^{(1-n/4)}$ (index modulo $n$). The drawing of the latter has step angle $2\pi/n-\pi/2$.
\end{enumerate}
\end{proposition}

\begin{proof}
(a) The entries $e^{2\pi ik(j-1)/n}$ run through the roots of unity of order dividing $n/\gcd(n,k)$, each taken $\gcd(n,k)$ times, and consecutive vertices differ in angle by $2\pi k/n$. (b) is a direct computation.

(c) Write $\mu_k=2\sqrt2\cos(2\pi(k+n/8)/n)$. This is largest when $k+n/8$ is as close as possible to a multiple of $n$, i.e.\ when $k\equiv-r$. The maximiser is unique unless $n/8$ is a half-integer, which happens exactly when $n\equiv4\pmod8$; this matches Proposition~\ref{prop:mult}, because then $\Phi=n\pi/4\equiv\pi$. The remaining claims follow from (a), from the equivalence $r=1\Leftrightarrow4<n<12$ together with the exclusion of $n=12\equiv4\pmod8$, and from $r=0$ when $n=3$.

(d) Put $\gamma=\pi/4-2\pi/n\in[0,\pi/4)$. Then $\mu_k>\mu_{n-1}$ if and only if the circular distance from $\pi/4+2\pi k/n$ to $0$ is less than $\gamma$. The points $\pi/4+2\pi k/n$ form a coset with spacing $h=2\pi/n$, and an open arc of length $2\gamma$ contains either $\lceil2\gamma/h\rceil-1$ or $\lceil2\gamma/h\rceil$ of them. Here $2\gamma/h=n/4-2$. The limits are clear.

(e) As in the proof of Proposition~\ref{prop:mult}, $\mu_k=\mu_{n-1}$ for some $k\neq n-1$ if and only if $\pi/4+2\pi k/n\equiv-(\pi/4-2\pi/n)$, that is, $k\equiv1-n/4\pmod n$. This requires $4\mid n$, and $1-n/4\not\equiv-1$ unless $n=8$.
\end{proof}

\begin{figure}[t]
\centering
\begin{tabular}{cccc}
\begin{tikzpicture}[scale=1.0]
\draw[gray!40,very thin] (-1.25,0)--(1.25,0); \draw[gray!40,very thin] (0,-1.25)--(0,1.25);
\node[circle,fill=black,inner sep=1.1pt,label={[font=\scriptsize,inner sep=1pt,label distance=1.5pt]0:1}] (c1) at (1.000,0.000) {};
\node[circle,fill=black,inner sep=1.1pt,label={[font=\scriptsize,inner sep=1pt,label distance=1.5pt]-45:2}] (c2) at (0.707,-0.707) {};
\node[circle,fill=black,inner sep=1.1pt,label={[font=\scriptsize,inner sep=1pt,label distance=1.5pt]-90:3}] (c3) at (0.000,-1.000) {};
\node[circle,fill=black,inner sep=1.1pt,label={[font=\scriptsize,inner sep=1pt,label distance=1.5pt]-135:4}] (c4) at (-0.707,-0.707) {};
\node[circle,fill=black,inner sep=1.1pt,label={[font=\scriptsize,inner sep=1pt,label distance=1.5pt]-180:5}] (c5) at (-1.000,-0.000) {};
\node[circle,fill=black,inner sep=1.1pt,label={[font=\scriptsize,inner sep=1pt,label distance=1.5pt]135:6}] (c6) at (-0.707,0.707) {};
\node[circle,fill=black,inner sep=1.1pt,label={[font=\scriptsize,inner sep=1pt,label distance=1.5pt]90:7}] (c7) at (-0.000,1.000) {};
\node[circle,fill=black,inner sep=1.1pt,label={[font=\scriptsize,inner sep=1pt,label distance=1.5pt]45:8}] (c8) at (0.707,0.707) {};
\draw[-{Stealth[length=4pt]},shorten >=2pt,shorten <=2pt] (c1) -- (c2);
\draw[-{Stealth[length=4pt]},shorten >=2pt,shorten <=2pt] (c2) -- (c3);
\draw[-{Stealth[length=4pt]},shorten >=2pt,shorten <=2pt] (c3) -- (c4);
\draw[-{Stealth[length=4pt]},shorten >=2pt,shorten <=2pt] (c4) -- (c5);
\draw[-{Stealth[length=4pt]},shorten >=2pt,shorten <=2pt] (c5) -- (c6);
\draw[-{Stealth[length=4pt]},shorten >=2pt,shorten <=2pt] (c6) -- (c7);
\draw[-{Stealth[length=4pt]},shorten >=2pt,shorten <=2pt] (c7) -- (c8);
\draw[-{Stealth[length=4pt]},shorten >=2pt,shorten <=2pt] (c8) -- (c1);
\end{tikzpicture}
&
\begin{tikzpicture}[scale=1.0]
\draw[gray!40,very thin] (-1.25,0)--(1.25,0); \draw[gray!40,very thin] (0,-1.25)--(0,1.25);
\node[circle,fill=black,inner sep=1.1pt,label={[font=\scriptsize,inner sep=1pt,label distance=1.5pt]0:1}] (c1) at (1.000,0.000) {};
\node[circle,fill=black,inner sep=1.1pt,label={[font=\scriptsize,inner sep=1pt,label distance=1.5pt]45:2}] (c2) at (0.707,0.707) {};
\node[circle,fill=black,inner sep=1.1pt,label={[font=\scriptsize,inner sep=1pt,label distance=1.5pt]90:3}] (c3) at (0.000,1.000) {};
\node[circle,fill=black,inner sep=1.1pt,label={[font=\scriptsize,inner sep=1pt,label distance=1.5pt]135:4}] (c4) at (-0.707,0.707) {};
\node[circle,fill=black,inner sep=1.1pt,label={[font=\scriptsize,inner sep=1pt,label distance=1.5pt]180:5}] (c5) at (-1.000,0.000) {};
\node[circle,fill=black,inner sep=1.1pt,label={[font=\scriptsize,inner sep=1pt,label distance=1.5pt]-135:6}] (c6) at (-0.707,-0.707) {};
\node[circle,fill=black,inner sep=1.1pt,label={[font=\scriptsize,inner sep=1pt,label distance=1.5pt]-90:7}] (c7) at (-0.000,-1.000) {};
\node[circle,fill=black,inner sep=1.1pt,label={[font=\scriptsize,inner sep=1pt,label distance=1.5pt]-45:8}] (c8) at (0.707,-0.707) {};
\draw[-{Stealth[length=4pt]},shorten >=2pt,shorten <=2pt] (c1) -- (c2);
\draw[-{Stealth[length=4pt]},shorten >=2pt,shorten <=2pt] (c2) -- (c3);
\draw[-{Stealth[length=4pt]},shorten >=2pt,shorten <=2pt] (c3) -- (c4);
\draw[-{Stealth[length=4pt]},shorten >=2pt,shorten <=2pt] (c4) -- (c5);
\draw[-{Stealth[length=4pt]},shorten >=2pt,shorten <=2pt] (c5) -- (c6);
\draw[-{Stealth[length=4pt]},shorten >=2pt,shorten <=2pt] (c6) -- (c7);
\draw[-{Stealth[length=4pt]},shorten >=2pt,shorten <=2pt] (c7) -- (c8);
\draw[-{Stealth[length=4pt]},shorten >=2pt,shorten <=2pt] (c8) -- (c1);
\end{tikzpicture}
&
\begin{tikzpicture}[scale=1.0]
\draw[gray!40,very thin] (-1.25,0)--(1.25,0); \draw[gray!40,very thin] (0,-1.25)--(0,1.25);
\node[circle,fill=black,inner sep=1.1pt,label={[font=\scriptsize,inner sep=1pt,label distance=1.5pt]0:1}] (c1) at (1.000,0.000) {};
\node[circle,fill=black,inner sep=1.1pt,label={[font=\scriptsize,inner sep=1pt,label distance=1.5pt]90:3}] (c3) at (0.000,1.000) {};
\node[circle,fill=black,inner sep=1.1pt,label={[font=\scriptsize,inner sep=1pt,label distance=1.5pt]180:5}] (c5) at (-1.000,0.000) {};
\node[circle,fill=black,inner sep=1.1pt,label={[font=\scriptsize,inner sep=1pt,label distance=1.5pt]-90:7}] (c7) at (-0.000,-1.000) {};
\node[circle,fill=black,inner sep=1.1pt,] (o) at (0.000,0.000) {};
\node[font=\scriptsize] at (-0.62,0.42) {2,4,6,8};
\draw[-{Stealth[length=4pt]},shorten >=2pt,shorten <=2pt] (c1) to[bend left=12] (o);
\draw[-{Stealth[length=4pt]},shorten >=2pt,shorten <=2pt] (o) to[bend left=12] (c3);
\draw[-{Stealth[length=4pt]},shorten >=2pt,shorten <=2pt] (c3) to[bend left=12] (o);
\draw[-{Stealth[length=4pt]},shorten >=2pt,shorten <=2pt] (o) to[bend left=12] (c5);
\draw[-{Stealth[length=4pt]},shorten >=2pt,shorten <=2pt] (c5) to[bend left=12] (o);
\draw[-{Stealth[length=4pt]},shorten >=2pt,shorten <=2pt] (o) to[bend left=12] (c7);
\draw[-{Stealth[length=4pt]},shorten >=2pt,shorten <=2pt] (c7) to[bend left=12] (o);
\draw[-{Stealth[length=4pt]},shorten >=2pt,shorten <=2pt] (o) to[bend left=12] (c1);
\end{tikzpicture}
&
\begin{tikzpicture}[scale=1.0]
\draw[gray!40,very thin] (-1.25,0)--(1.25,0); \draw[gray!40,very thin] (0,-1.25)--(0,1.25);
\node[circle,fill=black,inner sep=1.1pt,label={[font=\scriptsize,inner sep=1pt,label distance=1.5pt]0:1}] (c1) at (1.000,0.000) {};
\node[circle,fill=black,inner sep=1.1pt,label={[font=\scriptsize,inner sep=1pt,label distance=1.5pt]135:2}] (c2) at (-0.707,0.707) {};
\node[circle,fill=black,inner sep=1.1pt,label={[font=\scriptsize,inner sep=1pt,label distance=1.5pt]-90:3}] (c3) at (-0.000,-1.000) {};
\node[circle,fill=black,inner sep=1.1pt,label={[font=\scriptsize,inner sep=1pt,label distance=1.5pt]45:4}] (c4) at (0.707,0.707) {};
\node[circle,fill=black,inner sep=1.1pt,label={[font=\scriptsize,inner sep=1pt,label distance=1.5pt]180:5}] (c5) at (-1.000,0.000) {};
\node[circle,fill=black,inner sep=1.1pt,label={[font=\scriptsize,inner sep=1pt,label distance=1.5pt]-45:6}] (c6) at (0.707,-0.707) {};
\node[circle,fill=black,inner sep=1.1pt,label={[font=\scriptsize,inner sep=1pt,label distance=1.5pt]90:7}] (c7) at (0.000,1.000) {};
\node[circle,fill=black,inner sep=1.1pt,label={[font=\scriptsize,inner sep=1pt,label distance=1.5pt]-135:8}] (c8) at (-0.707,-0.707) {};
\draw[-{Stealth[length=4pt]},shorten >=2pt,shorten <=2pt] (c1) -- (c2);
\draw[-{Stealth[length=4pt]},shorten >=2pt,shorten <=2pt] (c2) -- (c3);
\draw[-{Stealth[length=4pt]},shorten >=2pt,shorten <=2pt] (c3) -- (c4);
\draw[-{Stealth[length=4pt]},shorten >=2pt,shorten <=2pt] (c4) -- (c5);
\draw[-{Stealth[length=4pt]},shorten >=2pt,shorten <=2pt] (c5) -- (c6);
\draw[-{Stealth[length=4pt]},shorten >=2pt,shorten <=2pt] (c6) -- (c7);
\draw[-{Stealth[length=4pt]},shorten >=2pt,shorten <=2pt] (c7) -- (c8);
\draw[-{Stealth[length=4pt]},shorten >=2pt,shorten <=2pt] (c8) -- (c1);
\end{tikzpicture}
\\
\small (a) $\lambda=2\sqrt2$ & \small (b) $\lambda=0$, $x^{(1)}$ & \small (c) $\lambda=0$, $x^{(1)}+x^{(5)}$ & \small (d) $\lambda=-2\sqrt2$
\end{tabular}
\caption{Four eigenvectors of the directed $8$-cycle. The spectrum of $\cA(\dC_8)$ consists of the simple eigenvalues $\pm2\sqrt2$ and the double eigenvalues $\pm2$ and $0$. (a) $x^{(7)}$, for a simple eigenvalue: the regular octagon in arc order. (b) $x^{(1)}$: the same octagon traversed anticlockwise. (c) $x^{(1)}+x^{(5)}$, taken from the same eigenspace as (b): the even vertices all go to the origin, and every spoke carries one arc in each direction. (d) $x^{(3)}$, for a simple eigenvalue: an octagram.}
\label{fig:c8}
\end{figure}

\begin{example}[The directed $8$-cycle; Figure~\ref{fig:c8}]\label{ex:c8}
Here $r=1$, and the top eigenvector $x^{(7)}$ draws the regular octagon clockwise, in arc order. This is the best possible situation: $8\cdot\pi/4=2\pi$, so $\dC_8$ is balanced. The eigenvalue $0$ is double, with eigenvectors $x^{(1)}$ (an octagon) and $x^{(5)}$, where $x^{(5)}_j=(-1)^{j-1}x^{(1)}_j$. Their sum vanishes at every even vertex. Thus a perfectly valid eigenvector for $\lambda=0$ sends four vertices to the origin. The bottom eigenvector $x^{(3)}$ advances by $3\pi/4$ at each step and draws an octagram.
\end{example}

\begin{example}[The directed $24$-cycle]\label{ex:c24}
Here $r=3$. The top eigenvector, with $\lambda=2\sqrt2$ and $k=21$, winds around three times and places the $24$ vertices on $8$ points (Figure~\ref{fig:examples}(a)). The regular $24$-gon in arc order is $x^{(23)}$, with eigenvalue $2\sqrt2\cos(\pi/6)=\sqrt6$. This is only the third largest distinct eigenvalue, $N_{24}=3$, and it is double: its eigenspace also contains $x^{(19)}$, which steps by $-75^\circ$ and draws a star polygon.
\end{example}

\begin{remark}\label{rem:sahoo31}
In the proof of \cite[Theorem~3.1]{Sahoo} the eigenvalues of the full cycle permutation matrix are described as the primitive $n$-th roots of unity. In fact every $n$-th root of unity occurs, and by Proposition~\ref{prop:dcycle}(a) the eigenvectors $x^{(k)}$ with $\gcd(n,k)>1$ give non-injective drawings. The proviso in \cite[p.~199]{Sahoo} that not all components be real does not rule these out: for $n=8$ and $k=2$ the components are $1,i,-1,-i$, each appearing twice. Proposition~\ref{prop:dcycle} also shows that one has to say which eigenvector gives the visualisation, because for $n\ge13$ it is not the top one.
\end{remark}

\section{Degenerate eigenspaces}\label{sec:degenerate}

\begin{proposition}\label{prop:degenerate}
Let $M$ be a Hermitian matrix indexed by $V$, let $\lambda$ be an eigenvalue of multiplicity $m\ge2$ with eigenspace $E_\lambda$, and let $U\in\C^{V\times m}$ have orthonormal columns spanning $E_\lambda$.
\begin{enumerate}[label=(\alph*)]
\item For all $u\ne v$ there is a unit vector $x\in E_\lambda$ with $x_u=x_v$, and for every $v$ there is a unit vector $x\in E_\lambda$ with $x_v=0$. More generally, any $m-1$ homogeneous linear conditions on $x$ can be imposed at the same time.
\item The row map $r_\lambda\colon V\to\C^{1\times m}$, $v\mapsto U_{v,:}$, is determined by $E_\lambda$ up to right multiplication by some unitary $Q\in U(m)$. The projector $P_\lambda=UU^*$ depends only on $E_\lambda$, and $(P_\lambda)_{uv}=r_\lambda(u)r_\lambda(v)^*$. In particular
\[
\|r_\lambda(u)-r_\lambda(v)\|^2=(P_\lambda)_{uu}+(P_\lambda)_{vv}-2\operatorname{Re}(P_\lambda)_{uv}.
\]
\end{enumerate}
\end{proposition}

\begin{proof}
(a) Write $x=Uc$ with $c\in\C^m$. The conditions amount to at most $m-1$ homogeneous linear equations in $c$, so a nonzero solution exists; normalise it, using $\|Uc\|=\|c\|$. (b) If $U'$ is another such matrix, then $Q=U^*U'$ is unitary and $U'=UQ$, so $r'_\lambda=r_\lambda Q$ and $U'U'^*=UU^*$.
\end{proof}

\begin{corollary}\label{cor:degcycle}
Let $D$ be a cycle digraph with $\Phi(D)\equiv\pi$, that is, $n-2b\equiv4\pmod8$. Then every eigenvalue of $\cA(D)$, the largest one included, has a two-dimensional eigenspace. For any two vertices $u\ne v$ some unit top eigenvector satisfies $x_u=x_v$, and for any vertex $v$ some unit top eigenvector vanishes at $v$, so that its phase there is undefined. In particular the phase increments of a top eigenvector along the arcs are not determined by $D$.
\end{corollary}

\begin{proof}
Combine Proposition~\ref{prop:mult}(iii) with Proposition~\ref{prop:degenerate}(a).
\end{proof}

\begin{example}\label{ex:deg8}
Take $n=8$ and $b=2$; this is the case $n_0=4$, $t=1$ of \cite[Observation~3.5]{Sahoo}. Then $\Spec\cA(D)=\{\pm2\sqrt2\cos(\pi/8),\pm2\sqrt2\cos(3\pi/8)\}$, with every eigenvalue double. With $\alpha=\pi/8$ the top eigenspace is spanned by the vectors $x^{(0)}$ and $x^{(7)}$ of Theorem~\ref{thm:cycle}, because $\beta_0=\pi/8$ and $\beta_7\equiv-\pi/8$. A top eigenvector returned by a numerical routine is in general some combination $c_0x^{(0)}+c_7x^{(7)}$, and its entries do not have constant modulus. Reading off orientations from its phase increments, as in \cite[Section~5]{Sahoo}, is unreliable until one has singled out $x^{(0)}$ or $x^{(7)}$.
\end{example}

\begin{remark}\label{rem:basisfree}
For a repeated eigenvalue there are two ways to get a drawing. One can draw without choosing a basis, using the row map $r_\lambda(V)\subset\C^m\cong\R^{2m}$ and showing only quantities invariant under $U(m)$; classical multidimensional scaling of the distances in Proposition~\ref{prop:degenerate}(b) is one way to do this, and the result is canonical up to isometry. Alternatively one can break the symmetry on purpose, for example by a small perturbation, but then the result is no longer canonical.
\end{remark}

\section{Toward faithful eigenvector drawings}\label{sec:remedies}

\subsection{Tuning the phase}

\begin{proposition}\label{prop:tuned}
Let $m\ge1$, $\theta=2\pi/m$, and suppose that $D$ has connected underlying graph $G$ and a homomorphism $\ell\colon D\to\dC_m$. Then $H_\theta(D)=SA(G)S^*$ with $S=\diag(e^{-2\pi i\ell(v)/m})$. The eigenvalue $\lambda_1(H_\theta(D))=\rho(G)$ is simple, with eigenvector $x_v=e^{-2\pi i\ell(v)/m}p_v$. Thus $\Delta(x)$ is the image of $\ell$ in the regular $m$-gon, stretched radially by the Perron vector. For $m=8$ this is Theorem~\ref{thm:level}, up to the factor $\sqrt2$.
\end{proposition}

\begin{proof}
This follows from Lemma~\ref{lem:switch} and the Perron--Frobenius theorem, just as Theorem~\ref{thm:level} does.
\end{proof}

\begin{corollary}\label{cor:tunedcycle}
For $\dC_L$ and $\theta=2\pi/L$, the eigenvalue $\lambda_1(H_\theta)=2$ is simple, with eigenvector $e^{-2\pi i(j-1)/L}$; its drawing is the regular $L$-gon traversed clockwise in arc order. Sahoo's phase $\pi/4$ is the value that achieves this for $L=8$, which explains Example~\ref{ex:c8}.
\end{corollary}

\begin{corollary}[Alias-free level maps]\label{cor:alias}
Let $D$ be connected and graded with level function $\ell\colon V\to\Z$, and let $R=\max\ell-\min\ell$. For every integer $m\ge R+1$, the top eigenvector of $H_{2\pi/m}(D)$ satisfies $x_u=x_v$ if and only if $\ell(u)=\ell(v)$ and $p_u=p_v$. For $\cA(D)$, where $m=8$, this holds whenever $R\le7$. If $R\ge8$, vertices whose levels differ by a nonzero multiple of $8$ lie on a common ray (Example~\ref{ex:sahoo}(c)).
\end{corollary}

\begin{proof}
The reduction $\ell\bmod m$ is a homomorphism $D\to\dC_m$, and distinct integers in an interval of length $R<m$ stay distinct modulo $m$. Now apply Proposition~\ref{prop:tuned}.
\end{proof}

Let $g(D)$ be the greatest common divisor of the net lengths of the cycles of $G$, with $g(D)=0$ when $D$ is graded. A homomorphism $D\to\dC_m$ exists if and only if $m\mid g(D)$, and these are exactly the $m$ to which Proposition~\ref{prop:tuned} applies. If $g(D)=1$, no phase of the form $2\pi/m$ with $m\ge2$ balances $D$. Then $\lambda_1(H_\theta(D))<\rho(G)$ by Theorem~\ref{thm:bound}, and by Lemma~\ref{lem:quadratic} the top eigenvector maximises $\sum_{(u,v)\in E}\operatorname{Re}(\overline{x_u}e^{i\theta}x_v)$ over unit vectors. This is the spectral relaxation of an angular synchronisation problem in which each arc prescribes the offset $\theta$ \cite{Singer,Cucuringu}, and it is the reason why the magnetic eigenmaps of \cite{Fanuel} let the charge $q$ vary (so $\theta=2\pi q$). Choosing $\theta$ is therefore a modelling decision: it fixes the period modulo which levels are read. What remains after that, the merging of vertices with equal level and equal centrality, is intrinsic; twins (Proposition~\ref{prop:twins}) are an example.

\subsection{Unwrapped phases and layered drawings}

\begin{proposition}\label{prop:unwrap}
Let $D$ be connected and $\theta$-balanced with $\theta=2\pi/m$ for an integer $m\ge3$, and let $x$ be a top eigenvector of $H_\theta(D)$. Then $x_v\ne0$ for all $v$ and $\arg(x_v/x_u)\equiv-\theta$ for every arc $(u,v)$. If moreover $D$ is graded and $T$ is a spanning tree of $G$ rooted at $r$, define $\hat\ell(r)=0$ and $\hat\ell(v)=\hat\ell(u)-\frac1\theta\Arg(x_v/x_u)$ along the edges $\{u,v\}$ of $T$. Then $\hat\ell=\ell-\ell(r)$.
\end{proposition}

\begin{proof}
By Proposition~\ref{prop:tuned}, $x$ is a multiple of $(e^{-i\theta\ell(v)}p_v)_v$ with $p>0$, so $\arg(x_v/x_u)=-\theta(\ell(v)-\ell(u))=-\theta\varepsilon(u,v)$ for adjacent $u,v$. As $m\ge3$, the number $-\theta\varepsilon(u,v)$ lies in $(-\pi,\pi)$, hence $\Arg(x_v/x_u)=-\theta\varepsilon(u,v)$ and the recursion reads $\hat\ell(v)=\hat\ell(u)+\varepsilon(u,v)$. This is the defining recursion of $\ell-\ell(r)$.
\end{proof}

\begin{figure}[t]
\centering
\begin{tikzpicture}[scale=1.0]
\draw[gray!30] (-3.6,1.00)--(3.8,1.00); \node[font=\scriptsize,anchor=east] at (-3.7,1.00) {$\ell=-1$};
\draw[gray!30] (-3.6,0.00)--(3.8,0.00); \node[font=\scriptsize,anchor=east] at (-3.7,0.00) {$\ell=0$};
\draw[gray!30] (-3.6,-1.00)--(3.8,-1.00); \node[font=\scriptsize,anchor=east] at (-3.7,-1.00) {$\ell=1$};
\draw[gray!30] (-3.6,-2.00)--(3.8,-2.00); \node[font=\scriptsize,anchor=east] at (-3.7,-2.00) {$\ell=2$};
\draw[gray!30] (-3.6,-3.00)--(3.8,-3.00); \node[font=\scriptsize,anchor=east] at (-3.7,-3.00) {$\ell=3$};
\node[circle,fill=black,inner sep=1.1pt,label={[font=\scriptsize]above right:1}] (L1) at (0.968,0.00) {};
\node[circle,fill=black,inner sep=1.1pt,label={[font=\scriptsize]above right:2}] (L2) at (2.468,-1.00) {};
\node[circle,fill=black,inner sep=1.1pt,label={[font=\scriptsize]below:3}] (L3) at (2.700,-2.00) {};
\node[circle,fill=black,inner sep=1.1pt,label={[font=\scriptsize]below:4}] (L4) at (3.300,-2.00) {};
\node[circle,fill=black,inner sep=1.1pt,label={[font=\scriptsize]above right:5}] (L5) at (-0.704,-1.00) {};
\node[circle,fill=black,inner sep=1.1pt,label={[font=\scriptsize]above right:6}] (L6) at (-1.160,0.00) {};
\node[circle,fill=black,inner sep=1.1pt,label={[font=\scriptsize]above right:7}] (L7) at (-1.409,1.00) {};
\node[circle,fill=black,inner sep=1.1pt,label={[font=\scriptsize]left:8}] (L8) at (-1.796,-2.00) {};
\node[circle,fill=black,inner sep=1.1pt,label={[font=\scriptsize]above right:9}] (L9) at (-2.183,-1.00) {};
\node[circle,fill=black,inner sep=1.1pt,label={[font=\scriptsize]left:10}] (L10) at (-2.183,-3.00) {};
\draw[-{Stealth[length=4pt]},shorten >=2pt,shorten <=2pt] (L1) -- (L2);
\draw[-{Stealth[length=4pt]},shorten >=2pt,shorten <=2pt] (L2) -- (L3);
\draw[-{Stealth[length=4pt]},shorten >=2pt,shorten <=2pt] (L2) -- (L4);
\draw[-{Stealth[length=4pt]},shorten >=2pt,shorten <=2pt] (L1) -- (L5);
\draw[-{Stealth[length=4pt]},shorten >=2pt,shorten <=2pt] (L6) -- (L5);
\draw[-{Stealth[length=4pt]},shorten >=2pt,shorten <=2pt] (L7) -- (L6);
\draw[-{Stealth[length=4pt]},shorten >=2pt,shorten <=2pt] (L5) -- (L8);
\draw[-{Stealth[length=4pt]},shorten >=2pt,shorten <=2pt] (L9) -- (L8);
\draw[-{Stealth[length=4pt]},shorten >=2pt,shorten <=2pt] (L8) -- (L10);
\end{tikzpicture}
\caption{Layered drawing of the tree $T$ of Example~\ref{ex:sahoo}(a). The vertical coordinate is $-\ell(v)$, obtained by unwrapping the phases of the top eigenvector (Proposition~\ref{prop:unwrap}). The horizontal coordinate is the Fiedler vector of the underlying tree; the twins $3$ and $4$ have equal entries there and have been pulled apart slightly by hand. Every arc goes down exactly one layer.}
\label{fig:layered}
\end{figure}
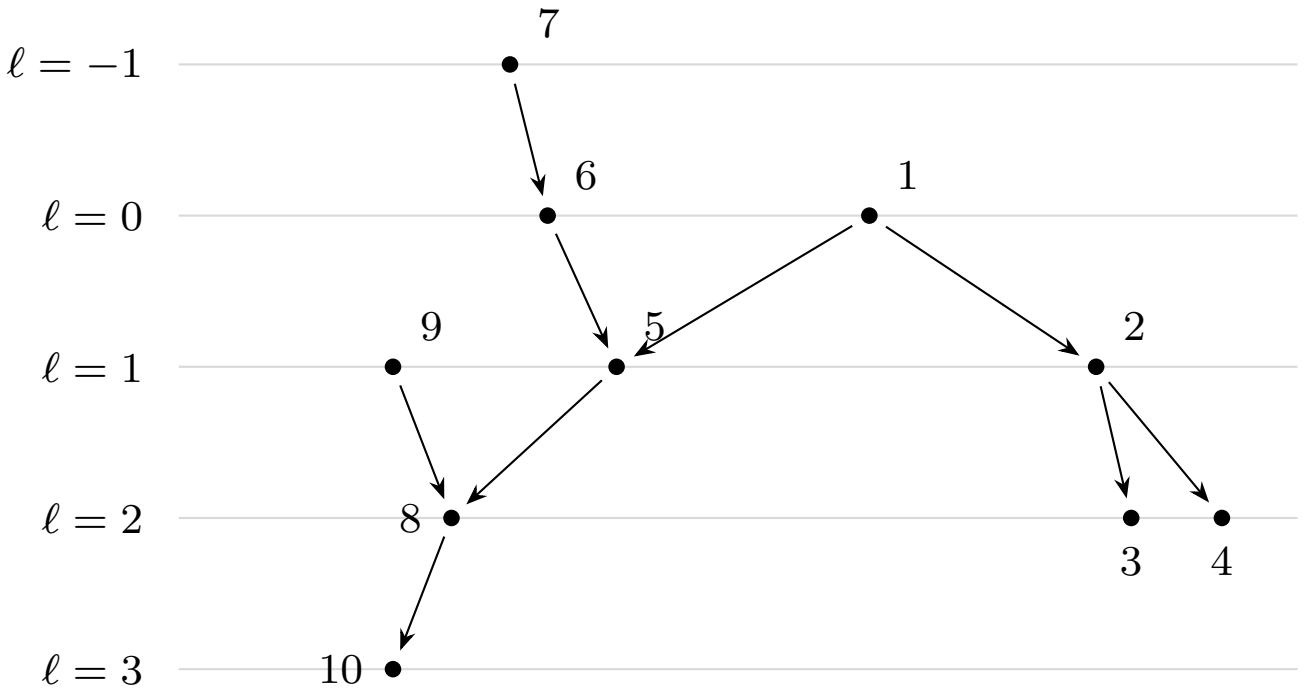

Proposition~\ref{prop:unwrap} suggests a \emph{layered eigenvector drawing} of a graded digraph: put $v$ at $(\xi_v,-\ell(v))$, where $\ell$ comes from unwrapping and $\xi$ is any undirected coordinate, for instance the Fiedler vector of $G$. Every arc then descends exactly one layer, as in layered drawings of Sugiyama type \cite{Sugiyama}; see Figure~\ref{fig:layered}. Unlike the polar level map, this drawing has no aliasing, and it separates vertices on the same level by an independent coordinate.

We stress that for digraphs that are exactly balanced or graded, breadth-first search finds the level function in linear time, so the spectral computation contributes only the undirected coordinates $p$ or $\xi$. The spectral point of view earns its keep for \emph{nearly} balanced digraphs, such as noisy data or digraphs with a few inconsistent arcs. There the top eigenvector of $H_\theta$ solves the synchronisation relaxation described above, and its unwrapped phase is a robust estimate of the level, much as in ranking by synchronisation \cite{Cucuringu} and in least-squares (Hodge) ranking \cite{JLYY}. Section~\ref{sec:stability} makes this statement quantitative.

\subsection{A diagnostic}

\begin{definition}
For $x\in\C^V$ and $\theta\in\R$ with $\sum_{(u,v)\in E}|x_u||x_v|>0$, the \emph{arc consistency} of $x$ is
\[
\kappa_\theta(x)=\frac{\sum_{(u,v)\in E}|x_u||x_v|\cos(\arg x_v-\arg x_u+\theta)}{\sum_{(u,v)\in E}|x_u||x_v|}\in[-1,1].
\]
\end{definition}

Clearly $\kappa_\theta(x)=1$ if and only if every arc whose endpoints both carry nonzero entries is drawn as a clockwise rotation through exactly $\theta$.

\begin{proposition}\label{prop:kappa}
Let $D$ have connected underlying graph $G$ and at least one arc, and let $x$ be a unit top eigenvector of $H_\theta(D)$. Then $\lambda_1(H_\theta(D))>0$ and
\[
\kappa_\theta(x)\ge\frac{\lambda_1(H_\theta(D))}{\rho(G)};\qquad\text{in particular}\qquad \kappa_{\pi/4}(x)\ge\frac{\lambda_1(\cA(D))}{\sqrt2\,\rho(G)}.
\]
Equality holds when $D$ is $\theta$-balanced, in which case both sides equal $1$. It also holds, for $\theta=\pi/4$, for every cycle digraph with a simple top eigenvalue; there both sides equal $\cos(\Phibar(D)/n)$.
\end{proposition}

\begin{proof}
$H_\theta(D)$ is a nonzero matrix with trace $0$, so $\lambda_1>0$. By Lemma~\ref{lem:quadratic}, $\lambda_1=x^*H_\theta(D)x=\kappa_\theta(x)\cdot|x|^{T}A(G)|x|$, and $0<|x|^{T}A(G)|x|\le\rho(G)$; the inequality follows. Now let $D$ be a cycle digraph with simple top eigenvalue. Then $x$ is a multiple of some $x^{(k)}$ from Theorem~\ref{thm:cycle} with $\cos\beta_k=\cos(\Phibar/n)$, and all its entries have the same modulus. A forward arc $(j,j+1)$ contributes $\cos(\beta_k-\pi/4+\pi/4)=\cos\beta_k$, and a backward arc $(j+1,j)$ contributes $\cos(-\beta_k-\pi/4+\pi/4)=\cos\beta_k$. Hence $\kappa_{\pi/4}(x)=\cos(\Phibar/n)=\lambda_1/(2\sqrt2)$, while $\rho(C_n)=2$.
\end{proof}

\begin{remark}\label{rem:report}
We suggest that any eigenvector drawing be accompanied by three numbers:
\begin{enumerate}[label=(\roman*)]
\item the multiplicity of the eigenvalue drawn and its gap to the rest of the spectrum, since by the Davis--Kahan theorem \cite{DavisKahan} a perturbation of norm $\delta$ rotates the eigenvector by $O(\delta/\mathrm{gap})$ (for reversed arcs, Theorem~\ref{thm:stability} gives an explicit bound);
\item the number of distinct points in the drawing, or its minimum separation;
\item the arc consistency $\kappa_\theta$.
\end{enumerate}
A drawing for a multiple eigenvalue should be replaced by a basis-free drawing (Remark~\ref{rem:basisfree}).
\end{remark}

\section{Stability of level maps under arc reversals}\label{sec:stability}

Section~\ref{sec:balanced} describes the top drawing of a digraph that is exactly balanced. As we noted after Proposition~\ref{prop:unwrap}, such digraphs do not need a spectral method at all, because breadth-first search finds the levels. The drawing is worth computing only if it degrades gracefully when the input is slightly wrong. In this section we show that it does. We bound the damage done by a set of reversed arcs in terms of the Perron vector and the spectral gap of the underlying graph. Throughout we work with $H_\theta$ for $\theta=2\pi/m$, which covers $\cA(D)$ (the case $m=8$) as well as the tuned phases of Section~\ref{sec:remedies}.

\subsection{A ground-state identity}

The first step is an exact formula for the deficit $\rho(G)-\lambda_1(H_\theta(D))$ appearing in Theorem~\ref{thm:bound}.

\begin{lemma}[Ground-state identity]\label{lem:groundstate}
Let $D$ be an oriented graph with connected underlying graph $G$, let $\theta\in\R$, and let $p$ be the unit Perron vector of $G$ and $\rho=\rho(G)$. For $y\in\C^V$ put $x_v=p_vy_v$. Then
\[
\rho\sum_{v\in V}p_v^2|y_v|^2-x^*H_\theta(D)\,x=\sum_{(u,v)\in E}p_up_v\,\bigl|y_v-e^{-i\theta}y_u\bigr|^2 .
\]
Consequently
\begin{equation}\label{eq:groundstate}
\rho(G)-\lambda_1(H_\theta(D))=\min\Bigl\{\sum_{(u,v)\in E}p_up_v\,\bigl|y_v-e^{-i\theta}y_u\bigr|^2 : \sum_{v}p_v^2|y_v|^2=1\Bigr\}.
\end{equation}
\end{lemma}

\begin{proof}
Since $\rho p_v=\sum_{u\sim v}p_u$, we have
\[
\rho\sum_vp_v^2|y_v|^2=\sum_vp_v|y_v|^2\sum_{u\sim v}p_u=\sum_{(u,v)\in E}p_up_v\,(|y_u|^2+|y_v|^2).
\] By Lemma~\ref{lem:quadratic}, $x^*H_\theta(D)x=\sum_{(u,v)\in E}p_up_v\,2\operatorname{Re}(\overline{y_u}e^{i\theta}y_v)$. Subtracting, each arc contributes $p_up_v\,|y_u-e^{i\theta}y_v|^2=p_up_v\,|y_v-e^{-i\theta}y_u|^2$. Because $p>0$, the map $y\mapsto x$ is a bijection taking $\{\sum_vp_v^2|y_v|^2=1\}$ onto the unit sphere, and \eqref{eq:groundstate} follows from the Rayleigh principle.
\end{proof}

\begin{remark}\label{rem:magnetic}
Give the edge $\{u,v\}$ of $G$ the weight $w_{uv}=p_up_v$. Then the weighted degree of $v$ is $\sum_{u\sim v}p_up_v=\rho\,p_v^2$, so the right-hand side of \eqref{eq:groundstate} is $\rho$ times the smallest eigenvalue of the normalised magnetic Laplacian of the weighted graph $(G,w)$ with signature $e^{i\theta\varepsilon(u,v)}$. In other words, the gap in Theorem~\ref{thm:bound} is exactly a magnetic ground-state energy, measured in the geometry of the Perron vector. Cheeger-type inequalities that relate such energies to a frustration index are proved in \cite{LLPP}. Combined with Lemma~\ref{lem:groundstate}, they should give lower bounds on $\rho(G)-\lambda_1(H_\theta(D))$; we leave this for future work and use the identity only for upper bounds.
\end{remark}

\subsection{The stability theorem}

We now fix the setting for the rest of the section. Let $D_0$ be an oriented graph with connected underlying graph $G$, let $m\ge3$, $\theta=2\pi/m$, and let $\ell\colon D_0\to\dC_m$ be a homomorphism. Let $F$ be a nonempty set of arcs of $D_0$, and let $D$ be obtained from $D_0$ by reversing every arc in $F$; the two digraphs have the same underlying graph $G$. We write $p$ for the unit Perron vector of $G$, $\rho=\lambda_1(G)$ and $\lambda_2=\lambda_2(G)$. Let $G_F$ be the graph formed by the edges underlying $F$, with spectral radius $\rho(F)$, degrees $d_F(v)$ and neighbourhoods $N_F(v)$. Set
\[
\Pi(F)=\sum_{(u,v)\in F}p_up_v,\qquad Q(F)=\sum_{v}d_F(v)\sum_{u\in N_F(v)}p_u^2,
\]
\[
\Gamma_\theta(F)=\rho-\lambda_2-2\sin\theta\,\rho(F),\qquad \varepsilon_\theta(F)=\frac{2\sin\theta\,\sqrt{Q(F)}}{\Gamma_\theta(F)}\quad\text{when }\Gamma_\theta(F)>0.
\]
By Proposition~\ref{prop:tuned}, the unit vector $x^0_v=e^{-i\theta\ell(v)}p_v$ spans the top eigenspace of $H_\theta(D_0)$; its drawing is the level map of $D_0$.

\begin{theorem}[Stability of level maps]\label{thm:stability}
In the setting above, let $x$ be a unit top eigenvector of $H_\theta(D)$.
\begin{enumerate}[label=(\alph*)]
\item $\lambda_1(H_\theta(D))\ge\rho-4\sin^2\theta\;\Pi(F)$.
\item If $\Gamma_\theta(F)>0$, then $\sin\angle(x,x^0)\le\varepsilon_\theta(F)$, where $\cos\angle(x,x^0)=|\langle x^0,x\rangle|$. If moreover $\varepsilon_\theta(F)<1$, then $\lambda_1(H_\theta(D))$ is simple.
\item If $\Gamma_\theta(F)>0$, there is $c\in\C$ with $|c|=1$ such that the set
\[
W=\bigl\{v\in V:\ \operatorname{round}\bigl(-\arg(\bar c\,x_v)/\theta\bigr)\not\equiv\ell(v)\pmod m\bigr\}
\]
of vertices drawn at a wrong level satisfies
\[
\sum_{v\in W}p_v^2\;\le\;\frac{2\,\varepsilon_\theta(F)^2}{\sin^2(\theta/2)}=\frac{32\cos^2(\theta/2)\,Q(F)}{\Gamma_\theta(F)^2}.
\]
Here $W$ also contains every $v$ with $x_v=0$, and ties in the rounding may be broken arbitrarily.
\end{enumerate}
\end{theorem}

\begin{proof}
(a) Apply Lemma~\ref{lem:groundstate} to $D$ with $y_v=e^{-i\theta\ell(v)}$, so that $\sum_vp_v^2|y_v|^2=1$. An arc $(u,v)$ of $D_0$ that is not reversed is an arc of $D$ with $\ell(v)=\ell(u)+1$, and it contributes $p_up_v|e^{-i\theta\ell(v)}-e^{-i\theta}e^{-i\theta\ell(u)}|^2=0$. If $(u,v)\in F$, then $D$ contains the arc $(v,u)$, and since $\ell(v)=\ell(u)+1$ the contribution is
\[
p_up_v\,\bigl|e^{-i\theta\ell(u)}-e^{-i\theta}e^{-i\theta(\ell(u)+1)}\bigr|^2=p_up_v\,|1-e^{-2i\theta}|^2=4\sin^2\theta\;p_up_v .
\]
Hence $\rho-\lambda_1(H_\theta(D))\le4\sin^2\theta\,\Pi(F)$.

(b) Put $H_0=H_\theta(D_0)$ and $E=H_\theta(D)-H_0$. By Lemma~\ref{lem:switch}, $H_0=SA(G)S^*$ with $S=\diag(e^{-i\theta\ell(v)})$, so $H_0x^0=\rho x^0$ and $\lambda_2(H_0)=\lambda_2$. The matrix $E$ vanishes outside $F$: for $(u,v)\in F$ we have $E_{uv}=e^{-i\theta}-e^{i\theta}=-2i\sin\theta$ and $E_{vu}=2i\sin\theta$. Thus $E=2\sin\theta\,K$, where $K$ is Hermitian with entries of modulus one on the edges of $G_F$ and zero elsewhere. Both $K$ and $-K$ are matrices of the form $H_{\pi/2}$ of an orientation of $G_F$, so Theorem~\ref{thm:bound}, applied to each component of $G_F$, gives $\|K\|\le\rho(F)$. By Weyl's inequality \cite[Theorem~4.3.1]{HornJohnson},
\[
\lambda_2(H_\theta(D))\le\lambda_2(H_0)+\|E\|\le\lambda_2+2\sin\theta\,\rho(F),\qquad\text{so}\qquad \rho-\lambda_2(H_\theta(D))\ge\Gamma_\theta(F)>0 .
\]
Complete $x=x_1$ to an orthonormal eigenbasis $x_1,\dots,x_n$ of $H_\theta(D)$ with eigenvalues $\lambda_1\ge\cdots\ge\lambda_n$, and write $x^0=\sum_jc_jx_j$, so that $\sin^2\angle(x,x^0)=\sum_{j\ge2}|c_j|^2$. Since $(H_\theta(D)-\rho)x^0=Ex^0$ and $\rho\ge\lambda_1\ge\lambda_j$ by Theorem~\ref{thm:bound},
\[
\|Ex^0\|^2=\sum_j|c_j|^2(\rho-\lambda_j)^2\ge\bigl(\rho-\lambda_2(H_\theta(D))\bigr)^2\sin^2\angle(x,x^0)\ge\Gamma_\theta(F)^2\sin^2\angle(x,x^0).
\]
On the other hand, by the Cauchy--Schwarz inequality,
\[
\|Ex^0\|^2=4\sin^2\theta\sum_v\Bigl|\sum_{u\in N_F(v)}K_{vu}x^0_u\Bigr|^2\le4\sin^2\theta\sum_vd_F(v)\sum_{u\in N_F(v)}p_u^2=4\sin^2\theta\,Q(F).
\]
Together these give $\sin\angle(x,x^0)\le\varepsilon_\theta(F)$. If $\lambda_1(H_\theta(D))$ had multiplicity at least two, Proposition~\ref{prop:degenerate}(a) would provide a unit top eigenvector orthogonal to $x^0$, for which $\sin\angle=1$; hence $\varepsilon_\theta(F)<1$ forces simplicity.

(c) If $\langle x^0,x\rangle=0$, then $\varepsilon_\theta(F)\ge1$ by (b), the right-hand side exceeds $1=\sum_vp_v^2$, and there is nothing to prove. Otherwise let $c=\langle x^0,x\rangle/|\langle x^0,x\rangle|$ and $y=\bar cx$. Then $t:=\langle x^0,y\rangle=|\langle x^0,x\rangle|$ is real and nonnegative, and
\[
\|y-x^0\|^2=2-2t\le2(1-t^2)=2\sin^2\angle(x,x^0)\le2\varepsilon_\theta(F)^2 .
\]
Let $v\in W$. If $y_v=0$, then $|y_v-x^0_v|=p_v$. Otherwise the rounding of $-\arg(y_v)/\theta$ misses $\ell(v)$ modulo $m$, so the angle $\alpha\in[0,\pi]$ between $y_v$ and $x^0_v=p_ve^{-i\theta\ell(v)}$ is at least $\theta/2$. The distance from $x^0_v$ to the ray through $y_v$ is $p_v\sin\alpha$ if $\alpha\le\pi/2$ and $p_v$ otherwise; as $\theta/2\le\pi/3$, in all cases $|y_v-x^0_v|\ge p_v\sin(\theta/2)$. Summing over $W$ gives $\sin^2(\theta/2)\sum_{v\in W}p_v^2\le\|y-x^0\|^2\le2\varepsilon_\theta(F)^2$. The final expression uses $\sin\theta=2\sin(\theta/2)\cos(\theta/2)$.
\end{proof}

For Sahoo's matrix the theorem reads as follows.

\begin{corollary}\label{cor:stabA}
Let $D_0$ admit a homomorphism to $\dC_8$, and let $D$ be obtained by reversing the arcs in $F$. Let $x$ be a unit top eigenvector of $\cA(D)$.
\begin{enumerate}[label=(\alph*)]
\item $\lambda_1(\cA(D))\ge\sqrt2\,\bigl(\rho(G)-2\,\Pi(F)\bigr)$, and $\kappa_{\pi/4}(x)\ge1-2\,\Pi(F)/\rho(G)$.
\item Suppose that the arcs in $F$ are pairwise disjoint and that $\Gamma:=\rho(G)-\lambda_2(G)-\sqrt2>0$. Then
\[
\sin\angle(x,x^0)\le\frac{\sqrt{2\,\sigma(F)}}{\Gamma}
\qquad\text{and}\qquad
\sum_{v\in W}p_v^2\le\frac{4\,\sigma(F)}{\sin^2(\pi/8)\,\Gamma^2}<\frac{27.4\,\sigma(F)}{\Gamma^2},
\]
where $\sigma(F)=\sum_{(u,v)\in F}(p_u^2+p_v^2)$ is the Perron mass of the endpoints of $F$.
\end{enumerate}
\end{corollary}

\begin{proof}
(a) Take $\theta=\pi/4$ in Theorem~\ref{thm:stability}(a) and use \eqref{eq:AH}; the bound on $\kappa$ then follows from Proposition~\ref{prop:kappa}. (b) If the arcs of $F$ are pairwise disjoint, $G_F$ is a matching, so $\rho(F)=1$, $d_F(v)=1$ on the endpoints, and $Q(F)=\sigma(F)$. Now apply Theorem~\ref{thm:stability}(b),(c) with $\theta=\pi/4$.
\end{proof}

\begin{remark}\label{rem:readstability}
Three features of Theorem~\ref{thm:stability} are worth pointing out.

First, the bounds are \emph{local}: $\Pi(F)$ and $Q(F)$ involve only the Perron entries at the endpoints of the reversed arcs. Reversing an arc between two peripheral vertices barely moves the drawing, while a single reversed arc between two hubs can move it a great deal. This is the quantitative content of the informal claim, made after Proposition~\ref{prop:unwrap}, that the top eigenvector gives a robust estimate of the level.

Second, the theorem needs a spectral gap. For dense or well-expanding underlying graphs $\rho-\lambda_2$ is large and the bounds are informative. For paths, cycles and many trees, $\rho-\lambda_2$ is of order $n^{-2}$ and the theorem says nothing. This matches Sections~\ref{sec:dcycles} and~\ref{sec:degenerate}, where precisely these graphs produced drawings that are fragile or not even well defined.

Third, by Lemma~\ref{lem:switch} the level function is determined only up to an additive constant, so some global rotation $c$ in part~(c) cannot be avoided. Part~(c) says that one rotation reads off the correct level on all of $V\setminus W$. In practice one fixes the rotation by prescribing the level of a single reference vertex, preferably one of large Perron entry.
\end{remark}

\begin{figure}[t]
\centering
\begin{tabular}{ccc}
\begin{tikzpicture}[scale=2.15]
\draw[gray!40,very thin] (-0.85,0)--(1.1,0); \draw[gray!40,very thin] (0,-1.1)--(0,0.15);
\draw[gray!45,ultra thin] (0.491,0.000)--(0.602,-0.602);
\draw[gray!45,ultra thin] (0.491,0.000)--(0.450,-0.450);
\draw[gray!45,ultra thin] (0.491,0.000)--(0.642,-0.642);
\draw[gray!45,ultra thin] (0.491,0.000)--(0.492,-0.492);
\draw[gray!45,ultra thin] (0.356,0.000)--(0.450,-0.450);
\draw[gray!45,ultra thin] (0.356,0.000)--(0.642,-0.642);
\draw[gray!45,ultra thin] (0.356,0.000)--(0.492,-0.492);
\draw[gray!45,ultra thin] (0.343,0.000)--(0.450,-0.450);
\draw[gray!45,ultra thin] (0.343,0.000)--(0.492,-0.492);
\draw[gray!45,ultra thin] (0.343,0.000)--(0.585,-0.585);
\draw[gray!45,ultra thin] (0.521,0.000)--(0.602,-0.602);
\draw[gray!45,ultra thin] (0.521,0.000)--(0.642,-0.642);
\draw[gray!45,ultra thin] (0.521,0.000)--(0.492,-0.492);
\draw[gray!45,ultra thin] (0.521,0.000)--(0.585,-0.585);
\draw[gray!45,ultra thin] (0.602,-0.602)--(0.000,-0.933);
\draw[gray!45,ultra thin] (0.602,-0.602)--(0.000,-0.740);
\draw[gray!45,ultra thin] (0.602,-0.602)--(0.000,-0.788);
\draw[gray!45,ultra thin] (0.602,-0.602)--(0.000,-0.890);
\draw[gray!45,ultra thin] (0.602,-0.602)--(0.000,-1.000);
\draw[gray!45,ultra thin] (0.450,-0.450)--(0.000,-0.933);
\draw[gray!45,ultra thin] (0.450,-0.450)--(0.000,-0.890);
\draw[gray!45,ultra thin] (0.450,-0.450)--(0.000,-1.000);
\draw[gray!45,ultra thin] (0.642,-0.642)--(0.000,-0.933);
\draw[gray!45,ultra thin] (0.642,-0.642)--(0.000,-0.740);
\draw[gray!45,ultra thin] (0.642,-0.642)--(0.000,-0.788);
\draw[gray!45,ultra thin] (0.642,-0.642)--(0.000,-0.890);
\draw[gray!45,ultra thin] (0.642,-0.642)--(0.000,-1.000);
\draw[gray!45,ultra thin] (0.492,-0.492)--(0.000,-0.933);
\draw[gray!45,ultra thin] (0.492,-0.492)--(0.000,-0.740);
\draw[gray!45,ultra thin] (0.492,-0.492)--(0.000,-1.000);
\draw[gray!45,ultra thin] (0.585,-0.585)--(0.000,-0.933);
\draw[gray!45,ultra thin] (0.585,-0.585)--(0.000,-0.740);
\draw[gray!45,ultra thin] (0.585,-0.585)--(0.000,-0.788);
\draw[gray!45,ultra thin] (0.585,-0.585)--(0.000,-0.890);
\draw[gray!45,ultra thin] (0.585,-0.585)--(0.000,-1.000);
\draw[gray!45,ultra thin] (0.000,-0.933)--(-0.488,-0.488);
\draw[gray!45,ultra thin] (0.000,-0.933)--(-0.488,-0.488);
\draw[gray!45,ultra thin] (0.000,-0.933)--(-0.405,-0.405);
\draw[gray!45,ultra thin] (0.000,-0.740)--(-0.488,-0.488);
\draw[gray!45,ultra thin] (0.000,-0.740)--(-0.488,-0.488);
\draw[gray!45,ultra thin] (0.000,-0.788)--(-0.301,-0.301);
\draw[gray!45,ultra thin] (0.000,-0.788)--(-0.488,-0.488);
\draw[gray!45,ultra thin] (0.000,-0.788)--(-0.488,-0.488);
\draw[gray!45,ultra thin] (0.000,-0.788)--(-0.405,-0.405);
\draw[gray!45,ultra thin] (0.000,-0.890)--(-0.301,-0.301);
\draw[gray!45,ultra thin] (0.000,-0.890)--(-0.488,-0.488);
\draw[gray!45,ultra thin] (0.000,-0.890)--(-0.488,-0.488);
\draw[gray!45,ultra thin] (0.000,-0.890)--(-0.405,-0.405);
\draw[gray!45,ultra thin] (0.000,-1.000)--(-0.301,-0.301);
\draw[gray!45,ultra thin] (0.000,-1.000)--(-0.488,-0.488);
\draw[gray!45,ultra thin] (0.000,-1.000)--(-0.488,-0.488);
\draw[gray!45,ultra thin] (0.000,-1.000)--(-0.405,-0.405);
\fill (0.491,0.000) circle (0.9pt);
\fill (0.356,0.000) circle (0.9pt);
\fill (0.343,0.000) circle (0.9pt);
\fill (0.521,0.000) circle (0.9pt);
\fill (0.602,-0.602) circle (0.9pt);
\fill (0.450,-0.450) circle (0.9pt);
\fill (0.642,-0.642) circle (0.9pt);
\fill (0.492,-0.492) circle (0.9pt);
\fill (0.585,-0.585) circle (0.9pt);
\fill (0.000,-0.933) circle (0.9pt);
\fill (0.000,-0.740) circle (0.9pt);
\fill (0.000,-0.788) circle (0.9pt);
\fill (0.000,-0.890) circle (0.9pt);
\fill (0.000,-1.000) circle (0.9pt);
\fill (-0.301,-0.301) circle (0.9pt);
\fill (-0.488,-0.488) circle (0.9pt);
\fill (-0.488,-0.488) circle (0.9pt);
\fill (-0.405,-0.405) circle (0.9pt);
\end{tikzpicture}
&
\begin{tikzpicture}[scale=2.15]
\draw[gray!40,very thin] (-0.85,0)--(1.1,0); \draw[gray!40,very thin] (0,-1.1)--(0,0.15);
\draw[gray!45,ultra thin] (0.492,-0.022)--(0.622,-0.609);
\draw[gray!45,ultra thin] (0.492,-0.022)--(0.468,-0.448);
\draw[gray!45,ultra thin] (0.492,-0.022)--(0.448,-0.687);
\draw[gray!45,ultra thin] (0.492,-0.022)--(0.507,-0.494);
\draw[gray!45,ultra thin] (0.350,-0.024)--(0.468,-0.448);
\draw[gray!45,ultra thin] (0.350,-0.024)--(0.448,-0.687);
\draw[gray!45,ultra thin] (0.350,-0.024)--(0.507,-0.494);
\draw[gray!45,ultra thin] (0.358,0.006)--(0.468,-0.448);
\draw[gray!45,ultra thin] (0.358,0.006)--(0.507,-0.494);
\draw[gray!45,ultra thin] (0.358,0.006)--(0.609,-0.591);
\draw[gray!45,ultra thin] (0.525,-0.022)--(0.622,-0.609);
\draw[gray!45,ultra thin] (0.525,-0.022)--(0.448,-0.687);
\draw[gray!45,ultra thin] (0.525,-0.022)--(0.507,-0.494);
\draw[gray!45,ultra thin] (0.525,-0.022)--(0.609,-0.591);
\draw[gray!45,ultra thin] (0.622,-0.609)--(-0.012,-0.954);
\draw[gray!45,ultra thin] (0.622,-0.609)--(-0.017,-0.754);
\draw[gray!45,ultra thin] (0.622,-0.609)--(-0.012,-0.803);
\draw[gray!45,ultra thin] (0.622,-0.609)--(-0.010,-0.908);
\draw[gray!45,ultra thin] (0.622,-0.609)--(0.149,-0.920);
\draw[gray!45,ultra thin] (0.468,-0.448)--(-0.012,-0.954);
\draw[gray!45,ultra thin] (0.468,-0.448)--(-0.010,-0.908);
\draw[gray!45,ultra thin] (0.468,-0.448)--(0.149,-0.920);
\draw[gray!45,ultra thin] (0.448,-0.687)--(-0.012,-0.954);
\draw[gray!45,ultra thin] (0.448,-0.687)--(-0.017,-0.754);
\draw[gray!45,ultra thin] (0.448,-0.687)--(-0.012,-0.803);
\draw[gray!45,ultra thin] (0.448,-0.687)--(-0.010,-0.908);
\draw[gray!45,ultra thin] (0.507,-0.494)--(-0.012,-0.954);
\draw[gray!45,ultra thin] (0.507,-0.494)--(-0.017,-0.754);
\draw[gray!45,ultra thin] (0.507,-0.494)--(0.149,-0.920);
\draw[gray!45,ultra thin] (0.609,-0.591)--(-0.012,-0.954);
\draw[gray!45,ultra thin] (0.609,-0.591)--(-0.017,-0.754);
\draw[gray!45,ultra thin] (0.609,-0.591)--(-0.012,-0.803);
\draw[gray!45,ultra thin] (0.609,-0.591)--(-0.010,-0.908);
\draw[gray!45,ultra thin] (0.609,-0.591)--(0.149,-0.920);
\draw[gray!45,ultra thin] (-0.012,-0.954)--(-0.487,-0.510);
\draw[gray!45,ultra thin] (-0.012,-0.954)--(-0.487,-0.510);
\draw[gray!45,ultra thin] (-0.012,-0.954)--(-0.399,-0.425);
\draw[gray!45,ultra thin] (-0.017,-0.754)--(-0.487,-0.510);
\draw[gray!45,ultra thin] (-0.017,-0.754)--(-0.487,-0.510);
\draw[gray!45,ultra thin] (-0.012,-0.803)--(-0.288,-0.317);
\draw[gray!45,ultra thin] (-0.012,-0.803)--(-0.487,-0.510);
\draw[gray!45,ultra thin] (-0.012,-0.803)--(-0.487,-0.510);
\draw[gray!45,ultra thin] (-0.012,-0.803)--(-0.399,-0.425);
\draw[gray!45,ultra thin] (-0.010,-0.908)--(-0.288,-0.317);
\draw[gray!45,ultra thin] (-0.010,-0.908)--(-0.487,-0.510);
\draw[gray!45,ultra thin] (-0.010,-0.908)--(-0.487,-0.510);
\draw[gray!45,ultra thin] (-0.010,-0.908)--(-0.399,-0.425);
\draw[gray!45,ultra thin] (0.149,-0.920)--(-0.288,-0.317);
\draw[gray!45,ultra thin] (0.149,-0.920)--(-0.487,-0.510);
\draw[gray!45,ultra thin] (0.149,-0.920)--(-0.487,-0.510);
\draw[gray!45,ultra thin] (0.149,-0.920)--(-0.399,-0.425);
\draw[red,thick,-{Stealth[length=4pt]},shorten >=1.5pt,shorten <=1.5pt] (0.149,-0.920)--(0.448,-0.687);
\fill (0.492,-0.022) circle (0.9pt);
\fill (0.350,-0.024) circle (0.9pt);
\fill (0.358,0.006) circle (0.9pt);
\fill (0.525,-0.022) circle (0.9pt);
\fill (0.622,-0.609) circle (0.9pt);
\fill (0.468,-0.448) circle (0.9pt);
\fill (0.448,-0.687) circle (0.9pt);
\fill (0.507,-0.494) circle (0.9pt);
\fill (0.609,-0.591) circle (0.9pt);
\fill (-0.012,-0.954) circle (0.9pt);
\fill (-0.017,-0.754) circle (0.9pt);
\fill (-0.012,-0.803) circle (0.9pt);
\fill (-0.010,-0.908) circle (0.9pt);
\fill (0.149,-0.920) circle (0.9pt);
\fill (-0.288,-0.317) circle (0.9pt);
\fill (-0.487,-0.510) circle (0.9pt);
\fill (-0.487,-0.510) circle (0.9pt);
\fill (-0.399,-0.425) circle (0.9pt);
\end{tikzpicture}
&
\begin{tikzpicture}[scale=2.15]
\draw[gray!40,very thin] (-0.85,0)--(1.1,0); \draw[gray!40,very thin] (0,-1.1)--(0,0.15);
\draw[gray!45,ultra thin] (0.489,0.006)--(0.610,-0.606);
\draw[gray!45,ultra thin] (0.489,0.006)--(0.457,-0.395);
\draw[gray!45,ultra thin] (0.489,0.006)--(0.650,-0.645);
\draw[gray!45,ultra thin] (0.489,0.006)--(0.475,-0.495);
\draw[gray!45,ultra thin] (0.352,0.005)--(0.457,-0.395);
\draw[gray!45,ultra thin] (0.352,0.005)--(0.650,-0.645);
\draw[gray!45,ultra thin] (0.352,0.005)--(0.475,-0.495);
\draw[gray!45,ultra thin] (0.248,-0.101)--(0.475,-0.495);
\draw[gray!45,ultra thin] (0.248,-0.101)--(0.571,-0.591);
\draw[gray!45,ultra thin] (0.524,-0.003)--(0.610,-0.606);
\draw[gray!45,ultra thin] (0.524,-0.003)--(0.650,-0.645);
\draw[gray!45,ultra thin] (0.524,-0.003)--(0.475,-0.495);
\draw[gray!45,ultra thin] (0.524,-0.003)--(0.571,-0.591);
\draw[gray!45,ultra thin] (0.610,-0.606)--(0.005,-0.935);
\draw[gray!45,ultra thin] (0.610,-0.606)--(-0.003,-0.747);
\draw[gray!45,ultra thin] (0.610,-0.606)--(0.000,-0.799);
\draw[gray!45,ultra thin] (0.610,-0.606)--(0.007,-0.895);
\draw[gray!45,ultra thin] (0.610,-0.606)--(0.005,-1.004);
\draw[gray!45,ultra thin] (0.457,-0.395)--(0.005,-0.935);
\draw[gray!45,ultra thin] (0.457,-0.395)--(0.007,-0.895);
\draw[gray!45,ultra thin] (0.457,-0.395)--(0.005,-1.004);
\draw[gray!45,ultra thin] (0.650,-0.645)--(0.005,-0.935);
\draw[gray!45,ultra thin] (0.650,-0.645)--(-0.003,-0.747);
\draw[gray!45,ultra thin] (0.650,-0.645)--(0.000,-0.799);
\draw[gray!45,ultra thin] (0.650,-0.645)--(0.007,-0.895);
\draw[gray!45,ultra thin] (0.650,-0.645)--(0.005,-1.004);
\draw[gray!45,ultra thin] (0.475,-0.495)--(0.005,-0.935);
\draw[gray!45,ultra thin] (0.475,-0.495)--(-0.003,-0.747);
\draw[gray!45,ultra thin] (0.475,-0.495)--(0.005,-1.004);
\draw[gray!45,ultra thin] (0.571,-0.591)--(0.005,-0.935);
\draw[gray!45,ultra thin] (0.571,-0.591)--(-0.003,-0.747);
\draw[gray!45,ultra thin] (0.571,-0.591)--(0.000,-0.799);
\draw[gray!45,ultra thin] (0.571,-0.591)--(0.007,-0.895);
\draw[gray!45,ultra thin] (0.571,-0.591)--(0.005,-1.004);
\draw[gray!45,ultra thin] (0.005,-0.935)--(-0.492,-0.496);
\draw[gray!45,ultra thin] (0.005,-0.935)--(-0.492,-0.496);
\draw[gray!45,ultra thin] (0.005,-0.935)--(-0.408,-0.412);
\draw[gray!45,ultra thin] (-0.003,-0.747)--(-0.492,-0.496);
\draw[gray!45,ultra thin] (-0.003,-0.747)--(-0.492,-0.496);
\draw[gray!45,ultra thin] (0.000,-0.799)--(-0.303,-0.306);
\draw[gray!45,ultra thin] (0.000,-0.799)--(-0.492,-0.496);
\draw[gray!45,ultra thin] (0.000,-0.799)--(-0.492,-0.496);
\draw[gray!45,ultra thin] (0.000,-0.799)--(-0.408,-0.412);
\draw[gray!45,ultra thin] (0.007,-0.895)--(-0.303,-0.306);
\draw[gray!45,ultra thin] (0.007,-0.895)--(-0.492,-0.496);
\draw[gray!45,ultra thin] (0.007,-0.895)--(-0.492,-0.496);
\draw[gray!45,ultra thin] (0.007,-0.895)--(-0.408,-0.412);
\draw[gray!45,ultra thin] (0.005,-1.004)--(-0.303,-0.306);
\draw[gray!45,ultra thin] (0.005,-1.004)--(-0.492,-0.496);
\draw[gray!45,ultra thin] (0.005,-1.004)--(-0.492,-0.496);
\draw[gray!45,ultra thin] (0.005,-1.004)--(-0.408,-0.412);
\draw[red,thick,-{Stealth[length=4pt]},shorten >=1.5pt,shorten <=1.5pt] (0.457,-0.395)--(0.248,-0.101);
\fill (0.489,0.006) circle (0.9pt);
\fill (0.352,0.005) circle (0.9pt);
\fill (0.248,-0.101) circle (0.9pt);
\fill (0.524,-0.003) circle (0.9pt);
\fill (0.610,-0.606) circle (0.9pt);
\fill (0.457,-0.395) circle (0.9pt);
\fill (0.650,-0.645) circle (0.9pt);
\fill (0.475,-0.495) circle (0.9pt);
\fill (0.571,-0.591) circle (0.9pt);
\fill (0.005,-0.935) circle (0.9pt);
\fill (-0.003,-0.747) circle (0.9pt);
\fill (0.000,-0.799) circle (0.9pt);
\fill (0.007,-0.895) circle (0.9pt);
\fill (0.005,-1.004) circle (0.9pt);
\fill (-0.303,-0.306) circle (0.9pt);
\fill (-0.492,-0.496) circle (0.9pt);
\fill (-0.492,-0.496) circle (0.9pt);
\fill (-0.408,-0.412) circle (0.9pt);
\end{tikzpicture}
\\
\small (a) $D_0$, balanced & \small (b) a central arc reversed & \small (c) a peripheral arc reversed
\end{tabular}
\caption{Top eigenvectors of $\cA$ for the digraph of Example~\ref{ex:stability} and two perturbations of it, each rotated to align with the level map and scaled so that the largest entry has modulus one. Arcs are drawn as grey segments; the reversed arc is shown as a red arrow. (a) The level map of the balanced digraph $D_0$: all vertices lie on the four rays at angles $0,-\pi/4,-\pi/2,-3\pi/4$. (b) After reversing the arc whose endpoints have the largest Perron mass, the points leave the rays visibly, but no vertex changes level ($\sin\angle\approx0.091$, $\varepsilon\approx0.268$). (c) After reversing the arc of smallest Perron mass the drawing hardly changes ($\sin\angle\approx0.051$, $\varepsilon\approx0.143$).}
\label{fig:stability}
\end{figure}
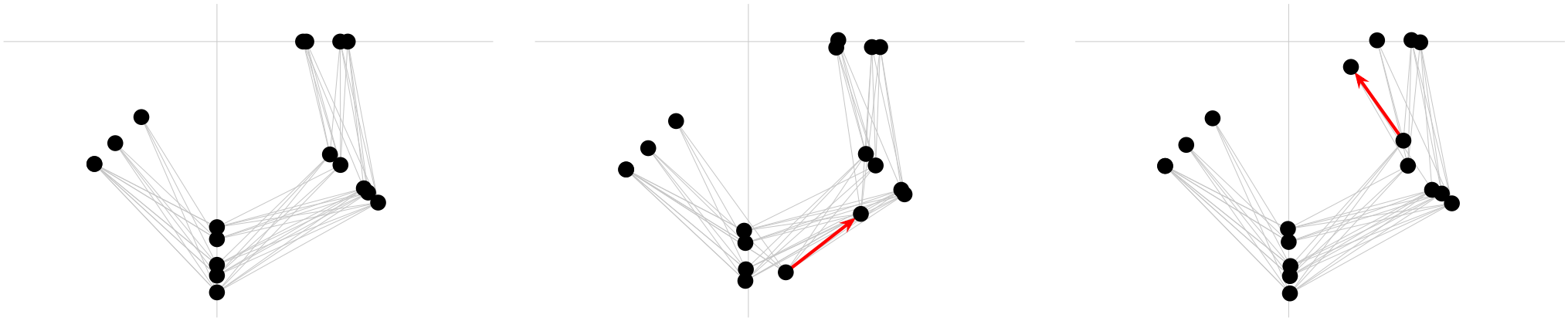

\begin{example}\label{ex:stability}
Take four levels of sizes $4,5,5,4$ ($n=18$) and include each possible arc from level $j$ to level $j+1$ independently with probability $0.8$; the instance in Figure~\ref{fig:stability} has $52$ arcs and is graded, hence balanced. Here $\rho(G)\approx6.299$, $\lambda_2(G)\approx2.530$ and $\Gamma\approx2.355$, and $\lambda_1(\cA(D_0))=\sqrt2\,\rho(G)\approx8.909$. We reverse one arc, either the arc with the largest value of $p_u^2+p_v^2$ (central) or the one with the smallest (peripheral).
\begin{center}
\small
\begin{tabular}{@{}lcccccc@{}}
\toprule
reversed arc & $\Pi(F)$ & $\lambda_1(\cA(D))$ & bound (a) & $\sin\angle(x,x^0)$ & $\varepsilon$ & $|W|$\\
\midrule
central & $0.099$ & $8.702$ & $8.629$ & $0.091$ & $0.268$ & $0$\\
peripheral & $0.024$ & $8.865$ & $8.841$ & $0.051$ & $0.143$ & $0$\\
\bottomrule
\end{tabular}
\end{center}
Both bounds hold, the eigenvalue bound (a) is within one percent of the truth, and the angle bound (b) is pessimistic by a factor of about three. The reversal at the hubs lowers $\lambda_1$ about four times as much, and rotates the eigenvector about twice as far, as the reversal at the periphery, in line with the Perron weights in Corollary~\ref{cor:stabA}.
\end{example}

\subsection{Choosing the phase}

Theorem~\ref{thm:stability} also bears on the choice of $\theta$, which we raised in Section~\ref{sec:remedies}. Let $D_0$ be graded with level range $R$. By Corollary~\ref{cor:alias}, every $m\ge R+1$ gives an alias-free level map. In the bound of Theorem~\ref{thm:stability}(c), $32\cos^2(\theta/2)\,Q(F)/\Gamma_\theta(F)^2$, the factor $\cos^2(\theta/2)$ stays below $1$ while $\Gamma_\theta(F)$ increases as $\theta$ decreases from $\pi/2$. So the worst-case guarantee does not deteriorate for smaller phases. It does not, however, single out a best phase. Table~\ref{tab:phase} shows what happens on average.

\begin{table}[t]
\centering
\caption{Mean fraction of vertices whose level is read off correctly from the top eigenvector of $H_{2\pi/m}(D)$, with the best global rotation, over $357$ connected random graded digraphs. Each has $40$ vertices with levels drawn uniformly from $\{0,1,2,3\}$ (so $R=3$); each possible arc between consecutive levels is present with probability $0.25$; and $12\%$ of the arcs, chosen uniformly, are reversed. The column $m=4$ corresponds to the Hermitian adjacency matrix $H_{\pi/2}$ and $m=8$ to Sahoo's matrix.}
\label{tab:phase}
\small
\begin{tabular}{@{}lcccccc@{}}
\toprule
$m$ & $4=R+1$ & $5$ & $8$ & $12$ & $16$ & $24$\\
\midrule
correct levels & $0.917$ & $0.882$ & $0.835$ & $0.817$ & $0.812$ & $0.808$\\
\bottomrule
\end{tabular}
\end{table}

The trend is monotone: the smallest alias-free value $m=R+1$ performs best, and Sahoo's choice $m=8$ is clearly worse when $R+1<8$. A heuristic explanation is that the angle separating neighbouring levels grows like $\theta$, whereas the perturbation $E$ in the proof of Theorem~\ref{thm:stability} grows only like $\sin\theta$; larger phases therefore leave more room before a vertex crosses a rounding boundary. We therefore recommend $\theta=2\pi/(R+1)$ for graded digraphs, with $R$ estimated, for example, from a first pass with a small phase. Turning this empirical observation into a theorem would require a bound that is sharper than Theorem~\ref{thm:stability} in its dependence on $\theta$.

\section{Concluding remarks}\label{sec:end}

Sahoo was right that eigenvectors of the complex adjacency matrix carry structural information about a digraph \cite{Sahoo}, and a single eigenvector does give a planar picture. The analysis above tells us what that picture is. For balanced digraphs the top eigenvector is a level map: orientations can be read off from it, but the drawing is a quotient, by level modulo $8$ and by undirected centrality. For directed cycles, the topologically faithful drawings sit inside the spectrum, not at its top, and they are often degenerate. Whenever an eigenvalue is repeated, the drawing is not canonical. These effects come from the fixed phase $\pi/4$, which is tied to the period $8$, and from working with one eigenvector at a time. Tuning the phase, unwrapping phases into levels, and using whole eigenspaces instead of single eigenvectors deal with them. Finally, the level map is not a fragile object: when the underlying graph has a reasonable spectral gap, a few reversed arcs move it only slightly, and mainly near the vertices they touch.


\paragraph{Numerical verification.} Every closed-form statement was checked numerically in double precision: Theorem~\ref{thm:cycle} and Proposition~\ref{prop:mult} for all orientations of cycles with $3\le n\le16$; Corollaries~\ref{cor:lambda1}--\ref{cor:counter} for all cycle digraphs with $n\le24$; Proposition~\ref{prop:dcycle} for $n\le400$; and Theorems~\ref{thm:bound} and \ref{thm:level} and Proposition~\ref{prop:kappa} on about two hundred random connected oriented graphs with $4\le n\le13$, balanced and unbalanced, each for $\theta\in\{\pi/4,\pi/3,0.7\}$. Lemma~\ref{lem:groundstate} was checked on $242$ random oriented graphs with random $\theta$. Theorem~\ref{thm:stability} was tested on $8439$ instances: random graded digraphs with $12$ to $60$ vertices and $2$ to $7$ levels, each arc between consecutive levels present with a probability drawn from $[0.3,0.9]$, reversal sets that were either arbitrary or matchings of up to one sixth of the arcs, and $m\in\{\max(R+1,3),8,R+6\}$. No violation of (a), (b) or (c) occurred; the smallest slack in (a) was $2.8\times10^{-4}$, and in the cases with $\varepsilon_\theta(F)<1$ the median of $\sin\angle(x,x^0)/\varepsilon_\theta(F)$ was $0.32$. All examples, figures and tables were recomputed. A script that reproduces these checks is available as supplementary material.


\section*{Acknowledgements}

\end{document}